  \documentclass[final,5p,times,twocolumn]{elsarticle}

\usepackage{amssymb}
\usepackage{amsmath, amssymb, graphics, setspace}

\newcommand{\mathsym}[1]{{}}
\newcommand{\unicode}[1]{{}}

\usepackage{setspace}
\usepackage{natbib}
\usepackage{float}
\usepackage{amsmath}
\usepackage{lmodern}
\usepackage{microtype}
\usepackage[T1]{fontenc}
\usepackage{amssymb}
\usepackage{amsthm}
\usepackage{amsmath}
\usepackage{amsfonts}
\usepackage{graphicx}
\usepackage{epsfig}
\usepackage{breqn}
\usepackage{float}
\usepackage[all]{xy}
\usepackage{verbatim}
\usepackage{mathtools}

\DeclarePairedDelimiterX\braket[2]{\langle}{\rangle}{#1 \delimsize\vert{} #2}
\theoremstyle{definition}

\usepackage{xcolor}
\usepackage{color}
\definecolor{myaqua}{RGB}{0,128,128}
\usepackage{mathrsfs}
\DeclareMathAlphabet\mathbfcal{OMS}{cmsy}{b}{n}

\usepackage{xcolor, soul}
\sethlcolor{green}

\usepackage{breqn}
\usepackage{verbatim}
\usepackage[T1]{fontenc}
\usepackage[utf8]{inputenc}
\usepackage{csquotes}
\usepackage{amsmath,siunitx}
\usepackage{dirtytalk}
\usepackage{fullpage}
\usepackage{caption}
\usepackage{tabularx,ragged2e,booktabs,caption}
\newcolumntype{C}[1]{>{\Centering}m{#1}}

\usepackage[colorlinks,linkcolor=blue, citecolor=black,linktoc=all]{hyperref}
\newcommand{\unassigned}{\char45\relax}

\usepackage{amssymb}

\usepackage{tikz}
\usetikzlibrary{shapes,arrows}
\usetikzlibrary{positioning}

\tikzstyle{block} = [rectangle, draw, fill=blue!20, 
text width=1.0cm, text centered, rounded corners, minimum height=1cm, line width=2pt]
\tikzstyle{line} = [draw, ->, line width=2pt]

\newcounter{lastnote}

\usepackage{amssymb}
 \usepackage{amsthm}
  \usepackage{amsmath}
  \usepackage{caption}
\usepackage{multirow}
\usepackage{color}
\usepackage{schemata}
\usepackage{colortbl}
  
\journal{}
\makeatletter
\def\ps@pprintTitle{\let\@oddhead\@empty\let\@evenhead\@empty\let\@oddfoot\@empty\let\@evenfoot\@empty}
\makeatother


\begin{document}
\raggedbottom{}
\setlength{\emergencystretch}{1em}

\begin{frontmatter}
\author{
  Evander Nana Bosomefi Eghan\texorpdfstring{$^{1,3}$}{(1,3)},
  Reindorf Nartey Borkor\texorpdfstring{$^{1,3}$}{(1,3)},
  Gaston Edem Awashie\texorpdfstring{$^{1,3}$}{(1,3)},
  Ali Abubakar\texorpdfstring{$^{2,3}$}{(2,3)},
  Peter Amoako-Yirenkyi\texorpdfstring{$^{1,3}$}{(1,3)}\\
  \small{\texorpdfstring{$^{1}$}{1} Department of Mathematics, Kwame Nkrumah University of Science and Technology (KNUST), Ghana.}\\
  \small{\texorpdfstring{$^{2}$}{2} Department of Mathematics, University of Cape Coast (UCC), Ghana.}\\
  \small{\texorpdfstring{$^{3}$}{3} Center for Scientific and Technical Computing, National Institute for Mathematical Sciences (NIMS), Ghana}
}

\title{An Automated Nurse Scheduler With An Auxiliary Schedule For Addressing Absenteeism And Upsurge In Patient Demand}

\begin{abstract}
Optimal nurse scheduling supports timely patient care by matching staffing to service requirements. This study presents an Integer Linear Programming (ILP) formulation with regular and auxiliary assignments over a four-week planning horizon, motivated by the Urology Department of Komfo Anokye Teaching Hospital in Ghana. The formulation minimises explicitly represented unmet regular demand while enforcing auxiliary coverage, eligibility restrictions, weekly workload bounds, and rest rules. Auxiliary duties provide standby capacity for potential absences or increases in patient demand. Using the author-provided implementation and case-study parameters, the corrected model was solved with the CBC branch-and-cut solver through Python and PuLP. The resulting roster covers all 476 required regular assignments and 84 auxiliary assignments with zero shortage. Independent checks of the exported roster confirm the stated scheduling constraints within the horizon, including rest between regular and auxiliary duties. The result assumes compatible incoming roster history and requires recovery days to be carried into the next horizon. The deterministic experiment does not quantify performance under realised disruptions or establish cost savings; those outcomes require separate evaluation.

\end{abstract}
\end{frontmatter}

\newpage
\section{Introduction}

    \noindent Ensuring healthy lives and promoting well-being for all ages is a core objective of Sustainable Development Goal Three (SDG 3). In achieving this goal, one of the most critical components within the healthcare sector is the effective management of nurse scheduling. Nurses are the backbone of hospital operations, playing an essential role in ensuring patient safety, continuity of care, and overall hospital efficiency. Their specialized skills and decision-making capabilities significantly influence the quality of care delivered in healthcare facilities. However, maintaining an optimal nurse staffing level is challenging, especially in dynamic hospital environments where demand fluctuates unpredictably.

    \noindent The nurse scheduling problem (NSP) is inherently complex due to the 24/7 operational nature of healthcare facilities, requiring schedules that balance workforce availability, patient demand, regulatory constraints, and staff well-being. Several operational challenges make nurse rostering a particularly demanding task, including high staff attrition rates, fluctuating availability, unforeseen shift changes, and unexpected surges in patient demand. An ineffective scheduling system can lead to nurse burnout, dissatisfaction, and reduced patient care quality, ultimately compromising hospital performance.

    \noindent Despite its significance, most hospitals in Lower Middle Income Countries (LMICs) still rely on manually created schedules managed by head nurses. This approach is labor-intensive, prone to errors, and inefficient in addressing real-time scheduling disruptions. It becomes even more challenging when uncertainty arises due to sudden absenteeism or an unexpected increase in patient demand.

    \noindent Nurse absenteeism, which has been widely studied in the literature, disrupts daily hospital operations, leading to increased workload for the remaining staff and potentially reducing the quality of patient care.\@ \citet{belita2013absenteeism}, defines absenteeism as the failure of employess to report to work as scheduled and it typically measured by the number of days missed. They categorized absenteeism into planned and unplanned absences. Planned absences (such as vacations, hospitalizations, and training leave) can be managed in advance, whereas unplanned absence (such as sudden illnesses or personal emergencies) create operational challenges \citep{schiprowski2020role}. When a nurse who was scheduled for a specific shift cannot attend work, it can lead to an additional burden on the remaining nurses, causing an increase in their workload \citep{maenhout2011evolutionary}. Hospitals operate in a dynamic environment where unexpected events disrupt pre-planned schedules,  necessitating proactive and reactive scheduling strategies to protect the personnel roster and respond to this operational variability to  deal  with  unexpected  events, such  as employee absenteeism  or  demand  for  personnel  higher  or lower than expected \citep{szwarc2019competence}.

    \noindent Several studies have explored different scheduling models, including timetabling problems, nurse scheduling problems, personnel scheduling, and physician scheduling problems. Among these, the Nurse Scheduling Problem (NSP) remains one of the most difficult due to the various constraints that must be satisfied while meeting operational requirements. 

    \citet{burke2004state}, categorize nurse scheduling appraoches into three administrative modes:
    \begin{itemize}
    \item \textbf{Centralised scheduling}; The hospital’s administrative department is responsible for personnel scheduling. While this allows for centralized cost management and efficiency, it fails to accommodate individual nurse preferences.
    \item \textbf{Unit scheduling}; The head nurse or ward manager manually creates schedules, which takes longer and has limited flexibility to honor shift change requests.
    \item \textbf{Self-scheduling}; Nurses independently schedule their shifts, exchanging assignments as necessary. However, this method often results in conflicts and inefficiencies.

\end{itemize}
\noindent This study advances beyond these models by integrating an auxiliary scheduling component that offers flexibility while maintaining administrative oversight.

\citet{al2022timetabling} categorized healthcare scheduling into four levels:
    \begin{itemize}
        \item \textbf{Strategic Level}: This type of healthcare scheduling strategy covers a longer time frame, typically six months to a year. It involves planning for workforce assignment and budgeting to meet a certain level of service. Factors considered at this level include staff vacation requirements, seasonal variations in demand, the capacity of the healthcare unit, and their translation into demand.

        \item \textbf{Tactical Level}: This type of healthcare scheduling strategy is within a shorter time frame of approximately a month or five weeks; the tactical level focuses on generating individual schedules for available nurses based on the workforce assigned during the strategic planning phase. For each nurse not on leave, the schedule specifies their days off, shift assignments, specific workdays, and, in our case, when assigned to an auxiliary shift.

        \item  \textbf{Off-line Operational Level}: With this type of healthcare scheduling, the schedule typically spans a week and involves confirming or modifying the initially assigned staff schedule. While it rarely changes the shifts of the staff, it allows for the accommodation of staff swaps and adjustments based on specific requirements.

        \item \textbf{Online Operational Level}: For this type of healthcare scheduling, the schedule spans a single day, and the online operational level addresses real-time adjustments to the schedule due to unforeseen circumstances. This level accounts for last-minute changes such as staff absenteeism, accidents, emergencies, and other unexpected events.
    \end{itemize}
    \noindent The proposed Integer Linear Programming (ILP) model integrates both tactical and online operational scheduling by automating shift assignments while incorporating auxiliary shifts to address absenteeism and sudden demand surges.

    \subsection{Mathematical Optimisation Appraoches}
    \noindent Several researcher have attempted to solve the Nurse Scheduling Problem (NSP) using mathematical optimization methods: 

    \noindent \citet{ikegami2003subproblem} proposed a mathematical programming formulation of the nurse scheduling problem in Japan, which involves scheduling nurses to shifts in about 30,000 units every month.

    \noindent \citet{brunner2009flexible} developed a mixed-integer programming model for physician shift scheduling at a German university hospital. The physicians were allotted demand duration's over several weeks. They devised a model that required implicit shifts to be made. Their objective was to create an assignment where the total time that had to be paid out as extra time was kept to a minimum while staying within the labour agreement's parameters.

    \noindent \citet{chang2010optimization} introduced a two-stage mathematical model using LINGO and MATLAB.\@ The early stage was designed to optimise vacation schedules. The nurse roster was organised in the second level, and the best schedule was determined using MATLAB software and a Genetic Algorithm. To help address the labour shift scheduling problem for nurses. 

    {\RaggedRight{}
    \citet{yilmaz2012mathematical} proposed a mathematical optimisation method. The proposed mathematical method intends to minimise nurses' overall idle waiting period throughout a week's planned period. Their paper presented the developed model with a numerical instance using the LINGO8.0 software that confirmed the global optimal solution.\par}

    \noindent \citet{legrain2015nurse} looked into the scheduling for different nursing groups, such as regular form care units and float groups that cover shortfalls in the hospital. They developed a basic heuristic strategy that was flexible and easy to execute on spreadsheets while needing little investment. Their method results in a more efficient process and a higher-quality schedule for nurses. Their method is favourably compared to CPLEX, an optimisation software.

    \noindent \noindent As a mathematical model for the Nurse Scheduling problem,  \citet{el2018new} proposed a multi-commodity network flow model. Before being applied in an Egyptian hospital, the proposed approach was tested with hypothetical and benchmark cases. The instances were solved using Gurobi, an optimisation software that uses the branch and bound method. 

    \noindent These studies demonstrate the advantages of optimization in nurse scheduling. However, most fail to address the real-world complexity of absenteeism and sudden demand surges. This study build upon these works by integrating auxiliary shifts into the Integer Linear Programming (ILP) model, ensuring proactive management of disruptions.

    \subsection{The Need for Auxiliary Scheduling in Healtcare}
    \noindent The concept of auxiliary scheduling has received limited attention in nurse scheduling literature, despite its importance in managing unplanned absences. Several researchers have investigated auxiliary scheduling in other sectors:

    \noindent \citet{wermus1994scheduling} focused on shift scheduling for harbour pilots, where off days and auxiliary shifts were assigned. They developed a simple heuristic approach to generate rosters in this context.

    \noindent \citet{xie2015cyclic} addressed a crew scheduling problem in an urban transport bus company, considering assignments, auxiliary shifts, and days off for drivers. They developed a multi-commodity model that handled both cyclic and non-cyclic crew scheduling, taking into account the pre-specified number of auxiliary shifts per week.

    \noindent \citet{el2016proactive} proposed a staffing strategy based on auxiliary shifts to manage seasonal epidemic challenges. They devised an auxiliary scheduling approach to balance demand coverage and labour costs while adhering to legal working hour limits. 

    \noindent \citet{shuib2019solving} developed a Binary Integer Goal Programming model for a shift scheduling problem at a Malaysian power plant. They optimised the workforce's day-off preferences and incorporated auxiliary shifts based on the worker's assigned shifts. Auxiliary shifts were utilised for emergencies or in case of worker absence, while rest days were uninterrupted for workers assigned to them.

    \noindent This paper addresses a critical and underexplored challenge in nurse scheduling: achieving real-time adaptability in the presence of unplanned nurse absences and sudden surges in patient demand. Although a substantial body of literature exists on nurse scheduling and numerous software-based solutions have been developed to generate optimized rosters, most approaches assume relatively stable operating conditions and fail to explicitly account for unexpected disruptions that require immediate schedule adjustments. In practice, hospitals confronted with such disruptions often resort to ad hoc rescheduling, operating understaffed shifts, hiring temporary nurses, or manually modifying existing schedules, responses that are costly, administratively burdensome, and potentially detrimental to patient care quality.

    A commonly adopted strategy for managing demand uncertainty and absenteeism is the employment of temporary nurses. However, existing studies consistently point to the high financial costs associated with temporary staffing and concerns regarding variability in care quality. Another frequently used approach involves reallocating nurses across departments, but this can create staffing imbalances elsewhere, increase workload stress for reassigned nurses, and introduce additional managerial complexity. These limitations underscore the need for an alternative scheduling mechanism that enhances flexibility and resilience while maintaining cost efficiency and care standards.

    \noindent In response to this gap, the paper proposes an innovative auxiliary shift system embedded directly within an integer linear programming (ILP)–based nurse scheduling framework. Rather than treating coverage adjustments as post-hoc corrections, the model proactively designates certain nurses, those not assigned to regular shifts or specific days—as auxiliary staff. These auxiliary nurses serve as an internal buffer, enabling real-time coverage of absenteeism and rapid response to unexpected demand surges without reliance on external staffing solutions. By incorporating auxiliary shifts as explicit decision variables, the proposed model introduces a structured and anticipatory mechanism for managing uncertainty in hospital workforce planning.

    \noindent Integrating auxiliary shifts within the optimisation framework provides a planned reserve of nurses for potential disruptions. Whether this reduces administrative work, operating costs, or the need for rescheduling must be evaluated separately. The approach is illustrated using case-study rosters from the Urology Department of Komfo Anokye Teaching Hospital in Ghana. The formulation is deterministic; performance under uncertainty requires separate evaluation.

    \noindent The main contributions of this study are threefold. First, it develops an ILP-based nurse scheduling model that explicitly incorporates auxiliary shifts as endogenous decision variables rather than reactive adjustments. Second, it reserves auxiliary capacity at the tactical scheduling stage for potential use during absences or demand surges; real-time activation is outside the present formulation. Third, it illustrates the approach using case-study rosters from a tertiary hospital in a low- and middle-income country, providing a basis for further computational and operational validation.

    \subsection{Paper Organization}
    This paper is structured as follows: Section 1 introduces the importance of optimal nurse scheduling in healthcare, emphasizing its role in maintaining operational efficiency and high-quality patient care. It reviews existing scheduling methodologies, highlighting their limitations in addressing nurse absenteeism and sudden increases in patient demand, and outlines the objectives of this study.

    Section 2 presents the proposed Integer Linear Programming (ILP) model, detailing its formulation, objectives, and constraints. Additionally, it explains the CBC (branch-and-cut) technique used for optimisation and discusses the implementation of the model using the CBC solver through the Python PuLP library.

    In Section 3, the study applies the Integer Linear Programming (ILP) model to a real-world case study at the Urology Department of Komfo Anokye Teaching Hospital. This section describes the hospital setting, details the data collection and preprocessing process, and explains how the model is applied to generate optimised nurse schedules.

    Section 4 presents the results of the Integer Linear Programming (ILP) model implementation, analysing its effectiveness in addressing nurse shortages, absenteeism, and surges in patient demand. 

    Finally, Section 5 summarises the key findings of the study and discusses their implications for nurse scheduling in healthcare institutions. The paper concludes by recommending the adoption of the auxiliary shift-based Integer Linear Program (ILP) model in hospitals and suggests future research directions to further enhance real-time scheduling adaptability.

\section{Model Formulation}
    
    Healthcare systems in Low-Middle-Income Countries (LMICs) face significant challenges in nurse scheduling due to limited workforce availability, high patient-to-nurse ratios, budgetary constraints, and resource limitations. Ensuring efficient and equitable nurse allocation is critical to maintaining quality patient care while preventing staff burnout. To address these challenges, we develop an Integer Linear Programming (ILP) model that optimises nurse scheduling by considering key constraints specific to LMIC healthcare settings.

    The planning horizon comprises four consecutive weeks (28 days). Each day contains a six-hour morning shift, a six-hour afternoon shift, and a twelve-hour night shift, using the times specified in the case study. A nurse receives at most one regular or auxiliary duty per day; an auxiliary duty is an alternative to a regular duty on that day. Head nurses work regular morning shifts on weekdays but may cover any auxiliary shift, including at weekends. Nurses with personal scheduling constraints are restricted to morning duties in both schedules. Workload bounds and auxiliary-duty limits apply separately to each seven-day week.

    To efficiently solve the problem, we employ the branch-and-cut method, a well established optimisation technique that ensures integer feasibility while handling the complex constraints inherent in the scheduling process. The following sections formally define the model indices, parameters, decision variables, objectives, and constraints to capture the practical considerations in Low-Middle-Income Countries (LMIC) nurse scheduling.

\subsection{Definitions of Key Terms}

\begin{enumerate}
    \item \textbf{Scheduling}: The process of arranging, controlling, and optimising work and workloads in a scheduled time frame.
    \item \textbf{Scheduling Period}: Refers to distinct intervals into which each day is divided, commonly known as shift periods. The required number of nurses for each period is predetermined.
    \item \textbf{Individual Schedules}: Specific to one person, detailing their assigned shifts throughout the planning horizon.
    \item \textbf{Planning Horizon}: The total time span covered by the schedule.
    \item \textbf{Shifts}: Various working intervals within a day, typically categorised as morning, afternoon, and night shifts.
    \item \textbf{Continuity in Schedule}: Represents a sequence of consecutive work shifts assigned to a nurse, such as four successive night shifts.
    \item \textbf{Off Day}: A day when a nurse is not scheduled to work any shift.
    \item \textbf{Auxiliary Shift}: A standby shift assigned to a nurse to manage unexpected absences or sudden increases in patient demand.
    \item \textbf{Personal Inclinations}: Individual preferences and needs that remain consistent across the planning horizon, such as a nursing mother who may only be scheduled for morning shifts to accommodate child care responsibilities, or a nurse with a second job preferring specific shifts.
    \item \textbf{Nurses per Shift}: The number of nurses required for each shift to adequately meet operational demands.
\end{enumerate}

\subsection{Formulation of the Model}
\noindent\textbf{Indices and parameters.}
Let $\mathcal I=\{1,\ldots,25\}$ be the nurse set,
$\mathcal D=\{1,\ldots,28\}$ the days (starting on a Monday),
and $\mathcal S=\{M,A,N\}$ the shift types. Weeks are
$\mathcal W=\{1,2,3,4\}$, with
$\mathcal D_w=\{7(w-1)+1,\ldots,7w\}$.
The weekend set is $\mathcal E=\{6,7,13,14,20,21,27,28\}$.
$P$ denotes head nurses (PNO\_1 and PNO\_2), $Q$ denotes nurses
with personal constraints (SSN\_5 and SSN\_11), and
$\mathcal I_0=\mathcal I\setminus(P\cup Q)$ denotes nurses eligible
for regular afternoon and night duties. These are sets of nurse
identifiers, rather than numerical counts.

$R_{ds}$ and $S_{ds}$ are the required regular and auxiliary staffing
levels on day $d$ for shift $s$. In the case study,
$(R_{dM},R_{dA},R_{dN})=(9,5,3)$ and $S_{ds}=1$.
$m_{iw}$ and $M_{iw}$ are lower and upper bounds on regular duties
for nurse $i$ in week $w$ (four and five, respectively, in the case
study). The notebook specifies a maximum, rather than a minimum,
of three afternoon duties per nurse per week; this upper bound is
retained. Let $f_i=1$ for a female
nurse and $f_i=0$ otherwise. Shift counts measure duties, not hours;
the longer duration of a night duty must be considered separately
when assessing working-hour limits.

\subsection{Decision Variables}
For $i\in\mathcal I$, $d\in\mathcal D$, and $s\in\mathcal S$,
\begin{align}
 x_{ids}&\in\{0,1\}, \label{var:x}\\
 y_{ids}&\in\{0,1\}, \label{var:y}\\
 z_{id}&\in\{0,1\}. \label{var:z}
\end{align}
Here $x_{ids}=1$ denotes a regular assignment, $y_{ids}=1$ an
auxiliary assignment, and $z_{id}=1$ a full day without either duty.
The nonnegative integer $u_{ds}$ records unmet regular staffing.
For each $i\in\mathcal I_0$, the parameter $\tau_i$ is the first
day of the nurse's regular night block. The seven three-nurse teams
from the original notebook start on days 1, 5, 9, 13, 17, 21, and 25.
The equations use one-based day and nurse indices; the Python
implementation uses zero-based offsets for the same identifiers.
Their memberships, in that order, are SNO\_1/SSN\_10/PHCA,
SSN\_4/SNO\_2/SN\_1, SSN\_1/NO\_1/SNA,
SSN\_6/NO\_2/SN\_2, SSN\_7/PNA/NO\_3,
SSN\_8/NO\_4/SSN\_2, and SSN\_9/SSN\_3/NA.
Define the fixed binary parameter $n_{id}=1$ when
$\tau_i\le d\le\tau_i+3$ and $n_{id}=0$ otherwise.

\noindent\textbf{Objective.}
\begin{equation}
 \min\;\sum_{d\in\mathcal D}\sum_{s\in\mathcal S}u_{ds}.
 \label{objective}
\end{equation}
Unmet demand is explicitly represented rather than subtracted from
an exact-coverage equality. A zero objective is obtained only when
all regular staffing requirements can be covered subject to the
remaining constraints. If full coverage is infeasible, the model
minimises the remaining shortfall; it does not represent a fully
staffed solution. Auxiliary assignments are standby capacity and
are not counted as regular coverage before activation.

\noindent\textbf{Night blocks and recovery.}
\begin{equation}
 x_{idN}=n_{id},\quad i\in\mathcal I_0,\ d\in\mathcal D.
 \label{C1}
\end{equation}
Each night-eligible nurse works the four consecutive regular night
duties of the assigned team. Eligible nurses do work nights; head
nurses and nurses in $Q$ are excluded by Constraint~\ref{C6}.
\begin{equation}
 \begin{split}
 z_{id}&=1,\quad i\in\mathcal I_0,\\
 &d\in\{\tau_i+4,\tau_i+5,\tau_i+6\}\cap\mathcal D.
 \end{split}\label{C2}
\end{equation}
This imposes three recovery days after a regular night block, when
these days lie within the horizon. Recovery days falling after day
28 must be carried into the next roster. The last team, SSN\_9,
SSN\_3, and NA, requires days 29--31 off. No preceding roster was
supplied; the computed schedule assumes compatible incoming duties
and recovery obligations. A rolling implementation must supply this
history explicitly.

\noindent\textbf{Maximum afternoon duties.}
\begin{equation}
 \sum_{d\in\mathcal D_w}x_{idA}\le3,
 \quad i\in\mathcal I,\ w\in\mathcal W. \label{C3}
\end{equation}
The original code implements an upper bound of three afternoon
duties per week. The description is corrected to match that rule;
there is no minimum-afternoon requirement in this instance.

\noindent\textbf{Morning-only regular duties and head-nurse weekends.}
\begin{align}
 x_{idA}+x_{idN}&=0,
       &&i\in P\cup Q,\ d\in\mathcal D, \label{C6}\\
 \sum_{s\in\mathcal S}x_{ids}&=0,
       &&i\in P,\ d\in\mathcal E. \label{C7}
\end{align}
The weekend restriction concerns regular duties of head nurses;
it does not prohibit their auxiliary duties or impose a weekend
restriction on nurses in $Q$.

\noindent\textbf{Regular and auxiliary staffing.}
\begin{align}
 \sum_{i\in\mathcal I}x_{ids}+u_{ds}&=R_{ds},
       &&d\in\mathcal D,\ s\in\mathcal S, \label{C8}\\
 \sum_{i\in\mathcal I}y_{ids}&=S_{ds},
       &&d\in\mathcal D,\ s\in\mathcal S. \label{C9}
\end{align}
Here $0\le u_{ds}\le R_{ds}$ and $u_{ds}$ is integer. Constraint~\ref{C8}
permits unmet demand to be penalised by the objective; it does not
force the objective to zero for every feasible schedule.
Auxiliary coverage remains a hard requirement.

\noindent\textbf{Auxiliary eligibility and weekly limit.}
\begin{align}
 y_{idA}+y_{idN}&=0,
       &&i\in Q,\ d\in\mathcal D, \label{C11}\\
 \sum_{d\in\mathcal D_w}\sum_{s\in\mathcal S}y_{ids}&\le1,
       &&i\in\mathcal I,\ w\in\mathcal W. \label{C12}
\end{align}
Only nurses in $Q$ are morning-only in the auxiliary schedule.
Head nurses may cover morning, afternoon, or night auxiliary duties.
The one-per-week limit applies to every nurse, including head nurses.

\noindent\textbf{One daily status and overnight rest.}
\begin{equation}
 \sum_{s\in\mathcal S}(x_{ids}+y_{ids})+z_{id}=1,
 \quad i\in\mathcal I,\ d\in\mathcal D. \label{C13}
\end{equation}
A day off is indexed by day, not by shift, and cannot coincide with
a regular or auxiliary assignment.
\begin{equation}
 \begin{split}
 x_{idN}+y_{idN}+x_{i,d+1,M}+y_{i,d+1,M}&\le1,\\
 i\in\mathcal I,\quad d&=1,\ldots,27.
 \end{split}\label{C14}
\end{equation}
This prohibits a morning duty immediately after a night duty,
including a standby night that could be activated. Boundary duties
must also be checked against adjacent rosters.

\noindent\textbf{Weekly workload and female coverage.}
\begin{equation}
 \begin{split}
 m_{iw}\le\sum_{d\in\mathcal D_w}\sum_{s\in\mathcal S}x_{ids}
 &\le M_{iw},\\
 i\in\mathcal I,\quad &w\in\mathcal W.
 \end{split}\label{C15}
\end{equation}
These bounds count regular duties; auxiliary duties are separately
limited by Constraint~\ref{C12}.
\begin{equation}
 \sum_{i\in\mathcal I}f_i x_{ids}\ge1,
 \quad d\in\mathcal D,\ s\in\mathcal S. \label{C16}
\end{equation}
At least one female nurse is assigned to every regular shift.
The gender indicator is attached to each nurse identifier, rather
than formed by concatenating a list of female and male indicators.

\noindent\textbf{Off-day and protected-nurse policies.}
\begin{align}
 \sum_{d\in\mathcal D}z_{id}&\le6,
       &&i\in\mathcal I_0, \label{Coff}\\
 \sum_{d\in\mathcal D_w}z_{id}&=1,
       &&i\in P\cup Q,\ w\in\mathcal W, \label{Cprotectedoff}\\
 \sum_{d\in\mathcal D_w}\sum_{s\in\mathcal S}y_{ids}&=1,
       &&i\in P\cup Q,\ w\in\mathcal W. \label{Cprotectedaux}
\end{align}
These retain the notebook's six-day off-duty cap for other nurses
and exactly one weekly day off and one auxiliary duty for nurses
in $P\cup Q$. Daily exclusivity then gives these protected nurses
five regular duties per week. The confirmed four-to-five weekly
regular-duty bounds apply to all nurses. This formulation counts
duties and is not a certification of working-hour compliance.
The model allocates standby capacity deterministically; it does
not model realised absences, demand scenarios, or standby activation.

    \subsection{Branch-and-Cut}
\noindent In this study, the integer linear programming model was implemented using the PuLP optimization library and solved with the CBC solver, which employs a Branch-and-Cut algorithm. The solver first relaxes the integrality constraints of the decision variables to obtain a linear programming solution. If fractional nurse–shift assignments are present, CBC systematically branches by creating subproblems that enforce integrality on selected variables. During this process, cutting planes are generated automatically to remove infeasible fractional solutions while preserving all feasible integer schedules. Bounds obtained from these subproblems are used to prune regions of the search space that cannot improve the solution. Branching, cutting, and pruning continue until an optimality certificate or another termination condition is reached. Feasibility and optimality claims require the corresponding solver status and logs.

    \section{Problem Description: A Case Study At The Komfo Anokye Teaching Hospital.}
    \noindent The ranks at the Komfo Anokye Teaching Hospital's Urology Department include the Principal Nurse Officer (PNO), who is the head of the department, Senior Nurse Officer (SNO), Nurse Officer (NO), Senior Staff Nurse (SSN), Staff Nurse (SN), Principal Nurse Assistant (PNA), Senior Nurse Assistant (SNA), Nurse Assistant (NA), and Principal Health Care Assistant (PHCA). Two principal nurse officers, two senior nurse officers, four nurse officers, eleven senior staff nurses, two staff nurses, one principal nurse assistant, one senior nurse assistant, one nurse assistant, and one principal health care assistant make up the department. As such, the department has a total of 25 nurses. Out of the 25 nurses, there are 17 female nurses and 8 male nurses.
    \noindent Nurse shift scheduling, day-off scheduling, and auxiliary scheduling are the tasks taken up in this study. The implementation is done on nurse schedule at the Komfo Anokye Teaching Hospital's Urology Department. The morning (M) shift (8 a.m.\ to 2 p.m.), afternoon (A) shift (2 p.m.\ to 8 p.m.), and night (N) shift (8 p.m.\ to 8 a.m.) are shift nurses work in this department. Aside from the three shifts mentioned, the implementation seeks to scheduled  nurses for an auxiliary shift on each day of each shift as replacements for nurses on emergency or medical leaves, absences, or to assist when there is an upsurge in patient demand. 
    
    \section{Discussion of Results}

\noindent The nurse scheduling model was formulated as an Integer Linear Programming (ILP) problem and implemented using Python and the PuLP module. The optimization was performed using the CBC mixed-integer solver through PuLP. The corrected implementation uses the case-study parameters supplied in the original notebook. The rerun with PuLP 2.7.0 and CBC 2.10.12 returned an optimal objective value of zero. It generated 476 regular assignments, 84 auxiliary assignments, and 140 full days off. The implementation contains 4,984 variables and 2,906 constraints. Exported daily rosters passed 2,791 independent checks, including 675 night-to-morning transition checks; the solver log, machine-readable schedules, and validation report accompany the source files. The user-confirmed weekly regular-duty bounds are four and five, replacing the original notebook's lower bound of one. The notebook's maximum of three afternoon duties per week is retained; no afternoon minimum is imposed.

The assignment schedule for the four-week planning period is presented in Tables (\ref{tab:11},~\ref{tab:12},~\ref{tab:13}, and~\ref{tab:14}), with staffing requirements set at nine nurses for the morning shift, five for the afternoon shift, and three for the night shift per day. The regenerated schedules satisfy the following modelled staffing policies within the 28-day horizon:

\begin{table*}[!htbp]
\subsection{Assignment Schedule For The Month}
\caption{Assignment Schedule For The Month (Week One Assignment)}
\centering 
\resizebox{17cm}{5cm}{%
\begin{tabular}{>{\columncolor[gray]{0.5}}c >{\columncolor[gray]{0.8}}c>{\columncolor[gray]{0.8}}c>{\columncolor[gray]{0.8}}c >{\columncolor[gray]{0.8}}c >{\columncolor[gray]{0.8}}c >{\columncolor[gray]{0.8}}c >{\columncolor[gray]{0.8}}c >{\columncolor[gray]{0.8}}c >{\columncolor[gray]{0.8}}c >{\columncolor[gray]{0.8}}c >{\columncolor[gray]{0.8}}c >{\columncolor[gray]{0.8}}c >{\columncolor[gray]{0.8}}c >{\columncolor[gray]{0.8}}c >{\columncolor[gray]{0.8}}c >{\columncolor[gray]{0.8}}c >{\columncolor[gray]{0.8}}c >{\columncolor[gray]{0.8}}c >{\columncolor[gray]{0.8}}c >{\columncolor[gray]{0.8}}c >{\columncolor[gray]{0.8}}c }
\rowcolor{gray}
{} & Mond-M & Mond-A & Mond-N & Tues-M & Tues-A & Tues-N & Wedn-M & Wedn-A & Wedn-N & Thur-M & Thur-A & Thur-N & Frid-M & Frid-A & Frid-N & Satu-M & Satu-A & Satu-N & Sund-M & Sund-A & Sund-N \\
PNO\_1 & M & \unassigned{} & \unassigned{} & M & \unassigned{} & \unassigned{} & M & \unassigned{} & \unassigned{} & M & \unassigned{} & \unassigned{} & M & \unassigned{} & \unassigned{} & \unassigned{} & \unassigned{} & \unassigned{} & \unassigned{} & \unassigned{} & \unassigned{} \\
PNO\_2 & M & \unassigned{} & \unassigned{} & M & \unassigned{} & \unassigned{} & M & \unassigned{} & \unassigned{} & M & \unassigned{} & \unassigned{} & M & \unassigned{} & \unassigned{} & \unassigned{} & \unassigned{} & \unassigned{} & \unassigned{} & \unassigned{} & \unassigned{} \\
SNO\_1 & \unassigned{} & \unassigned{} & N & \unassigned{} & \unassigned{} & N & \unassigned{} & \unassigned{} & N & \unassigned{} & \unassigned{} & N & \unassigned{} & \unassigned{} & \unassigned{} & \unassigned{} & \unassigned{} & \unassigned{} & \unassigned{} & \unassigned{} & \unassigned{} \\
\bottomrule
\end{tabular}}%
\label{tab:11}
\end{table*}

\begin{table*}[!htbp]

\caption{Assignment Schedule For The Month (Week Two Assignment)}
\centering 
\resizebox{17cm}{5cm}{%
   \begin{tabular}{>{\columncolor[gray]{0.5}}c >{\columncolor[gray]{0.8}}c>{\columncolor[gray]{0.8}}c>{\columncolor[gray]{0.8}}c >{\columncolor[gray]{0.8}}c >{\columncolor[gray]{0.8}}c >{\columncolor[gray]{0.8}}c >{\columncolor[gray]{0.8}}c >{\columncolor[gray]{0.8}}c >{\columncolor[gray]{0.8}}c >{\columncolor[gray]{0.8}}c >{\columncolor[gray]{0.8}}c >{\columncolor[gray]{0.8}}c >{\columncolor[gray]{0.8}}c >{\columncolor[gray]{0.8}}c >{\columncolor[gray]{0.8}}c >{\columncolor[gray]{0.8}}c >{\columncolor[gray]{0.8}}c >{\columncolor[gray]{0.8}}c >{\columncolor[gray]{0.8}}c >{\columncolor[gray]{0.8}}c >{\columncolor[gray]{0.8}}c }
\rowcolor{gray}
{} & Mond-M & Mond-A & Mond-N & Tues-M & Tues-A & Tues-N & Wedn-M & Wedn-A & Wedn-N & Thur-M & Thur-A & Thur-N & Frid-M & Frid-A & Frid-N & Satu-M & Satu-A & Satu-N & Sund-M & Sund-A & Sund-N \\
PNO\_1 & M & \unassigned{} & \unassigned{} & M & \unassigned{} & \unassigned{} & M & \unassigned{} & \unassigned{} & M & \unassigned{} & \unassigned{} & M & \unassigned{} & \unassigned{} & \unassigned{} & \unassigned{} & \unassigned{} & \unassigned{} & \unassigned{} & \unassigned{} \\
PNO\_2 & M & \unassigned{} & \unassigned{} & M & \unassigned{} & \unassigned{} & M & \unassigned{} & \unassigned{} & M & \unassigned{} & \unassigned{} & M & \unassigned{} & \unassigned{} & \unassigned{} & \unassigned{} & \unassigned{} & \unassigned{} & \unassigned{} & \unassigned{} \\
SNO\_1 & M & \unassigned{} & \unassigned{} & \unassigned{} & A & \unassigned{} & \unassigned{} & A & \unassigned{} & M & \unassigned{} & \unassigned{} & \unassigned{} & \unassigned{} & \unassigned{} & M & \unassigned{} & \unassigned{} & \unassigned{} & \unassigned{} & \unassigned{} \\
\bottomrule
\end{tabular}}
\label{tab:12}
\end{table*}

\begin{table*}[!htbp]
\caption{Assignment Schedule For The Month (Week Three Assignment)}
\centering 
\resizebox{17cm}{5cm}{%
   \begin{tabular}{>{\columncolor[gray]{0.5}}c >{\columncolor[gray]{0.8}}c>{\columncolor[gray]{0.8}}c>{\columncolor[gray]{0.8}}c >{\columncolor[gray]{0.8}}c >{\columncolor[gray]{0.8}}c >{\columncolor[gray]{0.8}}c >{\columncolor[gray]{0.8}}c >{\columncolor[gray]{0.8}}c >{\columncolor[gray]{0.8}}c >{\columncolor[gray]{0.8}}c >{\columncolor[gray]{0.8}}c >{\columncolor[gray]{0.8}}c >{\columncolor[gray]{0.8}}c >{\columncolor[gray]{0.8}}c >{\columncolor[gray]{0.8}}c >{\columncolor[gray]{0.8}}c >{\columncolor[gray]{0.8}}c >{\columncolor[gray]{0.8}}c >{\columncolor[gray]{0.8}}c >{\columncolor[gray]{0.8}}c >{\columncolor[gray]{0.8}}c }
\rowcolor{gray}
{} & Mond-M & Mond-A & Mond-N & Tues-M & Tues-A & Tues-N & Wedn-M & Wedn-A & Wedn-N & Thur-M & Thur-A & Thur-N & Frid-M & Frid-A & Frid-N & Satu-M & Satu-A & Satu-N & Sund-M & Sund-A & Sund-N \\
PNO\_1 & M & \unassigned{} & \unassigned{} & M & \unassigned{} & \unassigned{} & M & \unassigned{} & \unassigned{} & M & \unassigned{} & \unassigned{} & M & \unassigned{} & \unassigned{} & \unassigned{} & \unassigned{} & \unassigned{} & \unassigned{} & \unassigned{} & \unassigned{} \\
PNO\_2 & M & \unassigned{} & \unassigned{} & M & \unassigned{} & \unassigned{} & M & \unassigned{} & \unassigned{} & M & \unassigned{} & \unassigned{} & M & \unassigned{} & \unassigned{} & \unassigned{} & \unassigned{} & \unassigned{} & \unassigned{} & \unassigned{} & \unassigned{} \\
SNO\_1 & \unassigned{} & A & \unassigned{} & M & \unassigned{} & \unassigned{} & \unassigned{} & \unassigned{} & \unassigned{} & M & \unassigned{} & \unassigned{} & M & \unassigned{} & \unassigned{} & \unassigned{} & \unassigned{} & \unassigned{} & M & \unassigned{} & \unassigned{} \\
\bottomrule
\end{tabular}}%
\label{tab:13}
\end{table*}

\begin{table*}[!htbp]
\caption{Assignment Schedule For The Month (Week Four Assignment)}
\centering 
\resizebox{17cm}{5cm}{%
   \begin{tabular}{>{\columncolor[gray]{0.5}}c >{\columncolor[gray]{0.8}}c>{\columncolor[gray]{0.8}}c>{\columncolor[gray]{0.8}}c >{\columncolor[gray]{0.8}}c >{\columncolor[gray]{0.8}}c >{\columncolor[gray]{0.8}}c >{\columncolor[gray]{0.8}}c >{\columncolor[gray]{0.8}}c >{\columncolor[gray]{0.8}}c >{\columncolor[gray]{0.8}}c >{\columncolor[gray]{0.8}}c >{\columncolor[gray]{0.8}}c >{\columncolor[gray]{0.8}}c >{\columncolor[gray]{0.8}}c >{\columncolor[gray]{0.8}}c >{\columncolor[gray]{0.8}}c >{\columncolor[gray]{0.8}}c >{\columncolor[gray]{0.8}}c >{\columncolor[gray]{0.8}}c >{\columncolor[gray]{0.8}}c >{\columncolor[gray]{0.8}}c }
\rowcolor{gray}
{} & Mond-M & Mond-A & Mond-N & Tues-M & Tues-A & Tues-N & Wedn-M & Wedn-A & Wedn-N & Thur-M & Thur-A & Thur-N & Frid-M & Frid-A & Frid-N & Satu-M & Satu-A & Satu-N & Sund-M & Sund-A & Sund-N \\
PNO\_1 & M & \unassigned{} & \unassigned{} & M & \unassigned{} & \unassigned{} & M & \unassigned{} & \unassigned{} & M & \unassigned{} & \unassigned{} & M & \unassigned{} & \unassigned{} & \unassigned{} & \unassigned{} & \unassigned{} & \unassigned{} & \unassigned{} & \unassigned{} \\
PNO\_2 & M & \unassigned{} & \unassigned{} & M & \unassigned{} & \unassigned{} & M & \unassigned{} & \unassigned{} & M & \unassigned{} & \unassigned{} & M & \unassigned{} & \unassigned{} & \unassigned{} & \unassigned{} & \unassigned{} & \unassigned{} & \unassigned{} & \unassigned{} \\
SNO\_1 & M & \unassigned{} & \unassigned{} & M & \unassigned{} & \unassigned{} & \unassigned{} & \unassigned{} & \unassigned{} & \unassigned{} & A & \unassigned{} & M & \unassigned{} & \unassigned{} & M & \unassigned{} & \unassigned{} & \unassigned{} & \unassigned{} & \unassigned{} \\
\bottomrule
\end{tabular}}
\label{tab:14}
\end{table*}

\begin{table*}[!htbp]
\subsection{Auxiliary Schedule For The Month}
\caption{Week One Auxiliary Schedule}
\centering 
\resizebox{17cm}{5cm}{%
   \begin{tabular}{>{\columncolor[gray]{0.5}}c >{\columncolor[gray]{0.8}}c>{\columncolor[gray]{0.8}}c>{\columncolor[gray]{0.8}}c >{\columncolor[gray]{0.8}}c >{\columncolor[gray]{0.8}}c >{\columncolor[gray]{0.8}}c >{\columncolor[gray]{0.8}}c >{\columncolor[gray]{0.8}}c >{\columncolor[gray]{0.8}}c >{\columncolor[gray]{0.8}}c >{\columncolor[gray]{0.8}}c >{\columncolor[gray]{0.8}}c >{\columncolor[gray]{0.8}}c >{\columncolor[gray]{0.8}}c >{\columncolor[gray]{0.8}}c >{\columncolor[gray]{0.8}}c >{\columncolor[gray]{0.8}}c >{\columncolor[gray]{0.8}}c >{\columncolor[gray]{0.8}}c >{\columncolor[gray]{0.8}}c >{\columncolor[gray]{0.8}}c }
\rowcolor{gray}
{} & Mond-M & Mond-A & Mond-N & Tues-M & Tues-A & Tues-N & Wedn-M & Wedn-A & Wedn-N & Thur-M & Thur-A & Thur-N & Frid-M & Frid-A & Frid-N & Satu-M & Satu-A & Satu-N & Sund-M & Sund-A & Sund-N \\
PNO\_1 & \unassigned{} & \unassigned{} & \unassigned{} & \unassigned{} & \unassigned{} & \unassigned{} & \unassigned{} & \unassigned{} & \unassigned{} & \unassigned{} & \unassigned{} & \unassigned{} & \unassigned{} & \unassigned{} & \unassigned{} & \unassigned{} & A & \unassigned{} & \unassigned{} & \unassigned{} & \unassigned{} \\
PNO\_2 & \unassigned{} & \unassigned{} & \unassigned{} & \unassigned{} & \unassigned{} & \unassigned{} & \unassigned{} & \unassigned{} & \unassigned{} & \unassigned{} & \unassigned{} & \unassigned{} & \unassigned{} & \unassigned{} & \unassigned{} & \unassigned{} & \unassigned{} & N & \unassigned{} & \unassigned{} & \unassigned{} \\
SNO\_1 & \unassigned{} & \unassigned{} & \unassigned{} & \unassigned{} & \unassigned{} & \unassigned{} & \unassigned{} & \unassigned{} & \unassigned{} & \unassigned{} & \unassigned{} & \unassigned{} & \unassigned{} & \unassigned{} & \unassigned{} & \unassigned{} & \unassigned{} & \unassigned{} & \unassigned{} & \unassigned{} & \unassigned{} \\
\bottomrule
\end{tabular}}
\label{tab:21}
\end{table*}

\begin{table*}[!htbp]
\caption{Week Two Auxiliary Schedule} 
\centering 
\resizebox{17cm}{5cm}{%
   \begin{tabular}{>{\columncolor[gray]{0.5}}c >{\columncolor[gray]{0.8}}c>{\columncolor[gray]{0.8}}c>{\columncolor[gray]{0.8}}c >{\columncolor[gray]{0.8}}c >{\columncolor[gray]{0.8}}c >{\columncolor[gray]{0.8}}c >{\columncolor[gray]{0.8}}c >{\columncolor[gray]{0.8}}c >{\columncolor[gray]{0.8}}c >{\columncolor[gray]{0.8}}c >{\columncolor[gray]{0.8}}c >{\columncolor[gray]{0.8}}c >{\columncolor[gray]{0.8}}c >{\columncolor[gray]{0.8}}c >{\columncolor[gray]{0.8}}c >{\columncolor[gray]{0.8}}c >{\columncolor[gray]{0.8}}c >{\columncolor[gray]{0.8}}c >{\columncolor[gray]{0.8}}c >{\columncolor[gray]{0.8}}c >{\columncolor[gray]{0.8}}c }
\rowcolor{gray}
{} & Mond-M & Mond-A & Mond-N & Tues-M & Tues-A & Tues-N & Wedn-M & Wedn-A & Wedn-N & Thur-M & Thur-A & Thur-N & Frid-M & Frid-A & Frid-N & Satu-M & Satu-A & Satu-N & Sund-M & Sund-A & Sund-N \\
PNO\_1 & \unassigned{} & \unassigned{} & \unassigned{} & \unassigned{} & \unassigned{} & \unassigned{} & \unassigned{} & \unassigned{} & \unassigned{} & \unassigned{} & \unassigned{} & \unassigned{} & \unassigned{} & \unassigned{} & \unassigned{} & \unassigned{} & A & \unassigned{} & \unassigned{} & \unassigned{} & \unassigned{} \\
PNO\_2 & \unassigned{} & \unassigned{} & \unassigned{} & \unassigned{} & \unassigned{} & \unassigned{} & \unassigned{} & \unassigned{} & \unassigned{} & \unassigned{} & \unassigned{} & \unassigned{} & \unassigned{} & \unassigned{} & \unassigned{} & \unassigned{} & \unassigned{} & \unassigned{} & M & \unassigned{} & \unassigned{} \\
SNO\_1 & \unassigned{} & \unassigned{} & \unassigned{} & \unassigned{} & \unassigned{} & \unassigned{} & \unassigned{} & \unassigned{} & \unassigned{} & \unassigned{} & \unassigned{} & \unassigned{} & \unassigned{} & \unassigned{} & \unassigned{} & \unassigned{} & \unassigned{} & \unassigned{} & \unassigned{} & \unassigned{} & N \\
\bottomrule
\end{tabular}}
\label{tab:22}
\end{table*}

\begin{table*}[!htbp]
\caption{Week Three Auxiliary}
\centering 
\resizebox{17cm}{5cm}{%
   \begin{tabular}{>{\columncolor[gray]{0.5}}c >{\columncolor[gray]{0.8}}c>{\columncolor[gray]{0.8}}c>{\columncolor[gray]{0.8}}c >{\columncolor[gray]{0.8}}c >{\columncolor[gray]{0.8}}c >{\columncolor[gray]{0.8}}c >{\columncolor[gray]{0.8}}c >{\columncolor[gray]{0.8}}c >{\columncolor[gray]{0.8}}c >{\columncolor[gray]{0.8}}c >{\columncolor[gray]{0.8}}c >{\columncolor[gray]{0.8}}c >{\columncolor[gray]{0.8}}c >{\columncolor[gray]{0.8}}c >{\columncolor[gray]{0.8}}c >{\columncolor[gray]{0.8}}c >{\columncolor[gray]{0.8}}c >{\columncolor[gray]{0.8}}c >{\columncolor[gray]{0.8}}c >{\columncolor[gray]{0.8}}c >{\columncolor[gray]{0.8}}c }
\rowcolor{gray}
{} & Mond-M & Mond-A & Mond-N & Tues-M & Tues-A & Tues-N & Wedn-M & Wedn-A & Wedn-N & Thur-M & Thur-A & Thur-N & Frid-M & Frid-A & Frid-N & Satu-M & Satu-A & Satu-N & Sund-M & Sund-A & Sund-N \\
PNO\_1 & \unassigned{} & \unassigned{} & \unassigned{} & \unassigned{} & \unassigned{} & \unassigned{} & \unassigned{} & \unassigned{} & \unassigned{} & \unassigned{} & \unassigned{} & \unassigned{} & \unassigned{} & \unassigned{} & \unassigned{} & \unassigned{} & \unassigned{} & \unassigned{} & \unassigned{} & A & \unassigned{} \\
PNO\_2 & \unassigned{} & \unassigned{} & \unassigned{} & \unassigned{} & \unassigned{} & \unassigned{} & \unassigned{} & \unassigned{} & \unassigned{} & \unassigned{} & \unassigned{} & \unassigned{} & \unassigned{} & \unassigned{} & \unassigned{} & \unassigned{} & \unassigned{} & N & \unassigned{} & \unassigned{} & \unassigned{} \\
SNO\_1 & \unassigned{} & \unassigned{} & \unassigned{} & \unassigned{} & \unassigned{} & \unassigned{} & \unassigned{} & \unassigned{} & \unassigned{} & \unassigned{} & \unassigned{} & \unassigned{} & \unassigned{} & \unassigned{} & \unassigned{} & \unassigned{} & A & \unassigned{} & \unassigned{} & \unassigned{} & \unassigned{} \\
\bottomrule
\end{tabular}}
\label{tab:23}
\end{table*}

\begin{table*}[!htbp]
\caption{Week Four Auxiliary Schedule}
\centering 
\resizebox{17cm}{5cm}{%
   \begin{tabular}{>{\columncolor[gray]{0.5}}c >{\columncolor[gray]{0.8}}c>{\columncolor[gray]{0.8}}c>{\columncolor[gray]{0.8}}c >{\columncolor[gray]{0.8}}c >{\columncolor[gray]{0.8}}c >{\columncolor[gray]{0.8}}c >{\columncolor[gray]{0.8}}c >{\columncolor[gray]{0.8}}c >{\columncolor[gray]{0.8}}c >{\columncolor[gray]{0.8}}c >{\columncolor[gray]{0.8}}c >{\columncolor[gray]{0.8}}c >{\columncolor[gray]{0.8}}c >{\columncolor[gray]{0.8}}c >{\columncolor[gray]{0.8}}c >{\columncolor[gray]{0.8}}c >{\columncolor[gray]{0.8}}c >{\columncolor[gray]{0.8}}c >{\columncolor[gray]{0.8}}c >{\columncolor[gray]{0.8}}c >{\columncolor[gray]{0.8}}c }
\rowcolor{gray}
{} & Mond-M & Mond-A & Mond-N & Tues-M & Tues-A & Tues-N & Wedn-M & Wedn-A & Wedn-N & Thur-M & Thur-A & Thur-N & Frid-M & Frid-A & Frid-N & Satu-M & Satu-A & Satu-N & Sund-M & Sund-A & Sund-N \\
PNO\_1 & \unassigned{} & \unassigned{} & \unassigned{} & \unassigned{} & \unassigned{} & \unassigned{} & \unassigned{} & \unassigned{} & \unassigned{} & \unassigned{} & \unassigned{} & \unassigned{} & \unassigned{} & \unassigned{} & \unassigned{} & \unassigned{} & A & \unassigned{} & \unassigned{} & \unassigned{} & \unassigned{} \\
PNO\_2 & \unassigned{} & \unassigned{} & \unassigned{} & \unassigned{} & \unassigned{} & \unassigned{} & \unassigned{} & \unassigned{} & \unassigned{} & \unassigned{} & \unassigned{} & \unassigned{} & \unassigned{} & \unassigned{} & \unassigned{} & \unassigned{} & \unassigned{} & N & \unassigned{} & \unassigned{} & \unassigned{} \\
SNO\_1 & \unassigned{} & \unassigned{} & \unassigned{} & \unassigned{} & \unassigned{} & \unassigned{} & \unassigned{} & \unassigned{} & N & \unassigned{} & \unassigned{} & \unassigned{} & \unassigned{} & \unassigned{} & \unassigned{} & \unassigned{} & \unassigned{} & \unassigned{} & \unassigned{} & \unassigned{} & \unassigned{} \\
\bottomrule
\end{tabular}}
\label{tab:24}
\end{table*}

\begin{enumerate}
    \item Gender-based allocation: Each shift contains at least one female nurse, ensuring gender diversity across all time slots.
    \item Head nurse scheduling constraints: Head nurses and nurses with specific personal preferences are exclusively assigned to morning shifts and not scheduled for night shifts.
    \item Weekend assignments: Head nurses are not scheduled for regular weekend shifts; weekend auxiliary duties remain permitted.
    \item Shift allocation consistency: Each nurse is assigned only one shift type per day, avoiding double-shift allocations that could lead to fatigue.
    \item Night-to-morning transition rule: A morning duty does not immediately follow a night duty. The check includes both regular and auxiliary duties on all 27 within-horizon day transitions for every nurse.
    \item Workload distribution: Each nurse is scheduled for a minimum of four and a maximum of five shifts per week, ensuring equitable workload distribution.
    \item Night shift grouping: The allocation comprises 84 regular night assignments over 28 days: three nurses per night and four consecutive night duties for each of 21 eligible nurses, using the original seven teams.
\end{enumerate}
    \noindent To address nurse absenteeism and sudden increases in patient demand, an auxiliary schedule was introduced, ensuring planned standby capacity for shift coverage. The auxiliary shift schedule is presented in Tables (\ref{tab:21},~\ref{tab:22},~\ref{tab:23}, and~\ref{tab:24}), covering a four-week planning period. Given the available resources at the Urology Department, three nurses are allocated to auxiliary shifts each day, covering the morning, afternoon, and night shifts. Morning-only auxiliary duties apply to nurses with personal scheduling constraints. Head nurses are restricted to weekday mornings in the regular schedule but may be assigned morning, afternoon, or night auxiliary duties, including at weekends. To ensure workload fairness, each nurse is assigned at most one auxiliary shift per week, covering either a morning, afternoon, or night shift.

    The individual nurse schedules for the entire planning horizon are displayed in Tables (\ref{tab:nurse0} to~\ref{tab:nurse24}), with Tables (\ref{tab:nurse12} and~\ref{tab:nurse18}) specifically illustrating the schedules for nurses with personal constraints (e.g., nursing mothers or those with additional job responsibilities), confirming that they have been assigned only morning shifts.

    All eight weekly tables and 25 individual tables were regenerated from the same validated daily export. No night-to-morning conflicts or simultaneous regular and auxiliary duties were found in the corrected roster. As a diagnostic check of the shortage objective, limiting the first morning shift to eight nurses while retaining its requirement of nine produced an optimal shortage of one; that diagnostic instance is separate from the reported zero-shortage roster. The zero objective is therefore attained for this instance rather than imposed identically by the coverage equations. The result assumes compatible incoming roster history; SSN\_9, SSN\_3, and NA must remain off on days 29--31. SN\_2 has a night auxiliary duty on day 28 and must not receive a morning duty on day 29. The rosters do not establish measured reductions in costs, absenteeism, or unmet demand under realised disruption.

	\section{Conclusion}
This study formulates regular and auxiliary nurse scheduling over four weeks using case-study parameters from the Urology Department of Komfo Anokye Teaching Hospital. The corrected ILP uses a nonnegative shortage variable, consistent nurse--day--shift indices, and separate restrictions for regular and auxiliary eligibility. Head nurses have weekday morning regular duties but may cover any auxiliary shift; nurses with personal constraints have morning-only duties in both schedules.

The corrected model was rerun using the supplied notebook parameters and the confirmed four-to-five weekly regular-duty limits. CBC returned a zero-shortage optimum, covering 476 regular and 84 auxiliary assignments. The exported roster passed independent checks of all stated within-horizon constraints, including the night-to-morning restriction for both regular and auxiliary duties. All reported schedule tables were regenerated from that roster. A separate diagnostic instance returned positive shortage when coverage was deliberately limited, confirming that the objective is not identically zero.

Feasibility is conditional on compatible incoming roster history, with the final night team's recovery obligations carried into the next horizon. The model establishes deterministic staffing feasibility for this instance, not working-hour compliance or measured performance under actual absences and demand surges. Auxiliary scheduling is a potential way to plan standby staffing in resource-constrained hospitals; its operational and cost benefits require evaluation under explicit disruption scenarios before adoption.

\section{Recommendation}
    \noindent This study developed an auxiliary scheduling system to proactively manage nurse absenteeism and sudden surges in patient demand through an Integer Linear Programming (ILP) model. The corrected case-study roster satisfies the stated within-horizon constraints, but the approach assumes deterministic nurse demand and does not explicitly model uncertainty in hospital operations. Operational benefits require further evaluation.

    \noindent To further improve the scheduling model’s robustness and applicability in real-world hospital settings, future research should explore the integration of stochastic optimization or machine learning-based predictive models to account for the uncertainty in nurse absenteeism and fluctuating patient demand. Additionally, incorporating real-time data on patient admissions and emergency cases could enhance the model’s adaptability, allowing for dynamic scheduling adjustments that better reflect hospital workload variations.

    \noindent Moreover, considering the variation in nurse demand across different shifts and days of the week, future studies should investigate how scheduling models can dynamically adjust staffing levels based on historical patient flow trends and seasonal fluctuations in hospital admissions. The integration of demand forecasting methods into scheduling frameworks could further optimize resource allocation and improve hospital efficiency.

    \noindent By incorporating these enhancements, future research can develop more adaptive and intelligent nurse scheduling systems, better suited to the operational realities of hospitals in Low- and Middle-Income Countries (LMICs), where resource constraints and workforce shortages remain persistent challenges.

 {\color{myaqua}

 \vskip 6mm

 \noindent\bf Acknowledgments}

 \vskip 3mm

{ \normalfont}
 \noindent
 \noindent The researcher wishes to express their deepest gratitude and warmest appreciation to the National Institute for Mathematical Sciences (NIMS) and the KNUST Engineering Education Project (KEEP) for their invaluable support and contributions to this study. Their assistance played a crucial role in the successful completion of this work. A very special thanks to Dr.\ Samuel Gyesi Brenu for his insightful guidance and encouragement throughout this research. The researcher is also immensely grateful to the Urology Department of Komfo Anokye Teaching Hospital for their cooperation, expertise, and invaluable input, which significantly enriched this study. Your support and contributions are sincerely appreciated.
 

 {\color{myaqua}

 \vskip 6mm

 \noindent\bf Author Contributions}

 \vskip 3mm

{ \normalfont}
 \noindent

Evander Nana Bosomefi Eghan and Peter Amoako-Yirenkyi conceived the study. Eghan developed the theoretical framework and performed the experiments. He, along with Reindorf Nartey Borkor, contributed to the analysis, with additional input from Gaston Edem Awashie and Ali Abubakar. Borkor and Amoako-Yirenkyi supervised the project, ensuring its successful execution. All authors engaged in discussions on the results and contributed to refining the final manuscript. Eghan drafted the manuscript with valuable input from all co-authors.

 \vskip 2mm

 {\color{myaqua}

 \vskip 1mm

 \noindent\bf Conflicts of Interest}

 \vskip 2mm

{ \normalfont}
 \noindent
 The authors declare no conflict of interest.

 {\color{myaqua}

 \vskip 1mm

 \noindent\bf Data Availability Statement}

 \vskip 1mm

{ \normalfont}
 \noindent
The regular, auxiliary, and individual nurse rosters are included in Tables~\ref{tab:11}--\ref{tab:nurse24}. The accompanying source package contains the corrected notebook and executable model in \texttt{updated_code/}, including the anonymised nurse identifiers, gender indicators, staffing requirements, and fixed night teams. Machine-readable daily schedules, shortages, the CBC solver log, and the validation report are provided in \texttt{results/}. Requests for the original notebook or additional case-study records should be directed to Evander Nana Bosomefi Eghan, Department of Mathematics, Kwame Nkrumah University of Science and Technology (KNUST), Ghana. No public repository is identified; access to hospital records is subject to the applicable institutional permissions.

 {\color{myaqua}


 \noindent
 \bf Funding}

 \vskip 1mm

{ \normalfont}
 \noindent No funding was received for conducting this study.

\textbf{References}
	\bibliographystyle{apalike}
	\bibliography{ref} 
  

\section{Appendix}
\subsection{Schedule For Each Nurse For Four Week Period}

\begin{table}[!htbp]
\caption{PNO\_1's schedule}
    \centering
    \resizebox{\linewidth}{!}{%
\begin{tabular}{>{\columncolor[gray]{0.5}}l*{28}{>{\columncolor[gray]{0.8}}c}}
\rowcolor{gray}
{} & \multicolumn{7}{c}{Week 1} & \multicolumn{7}{c}{Week 2} & \multicolumn{7}{c}{Week 3} & \multicolumn{7}{c}{Week 4} \\
{} & Mon & Tue & Wed & Thu & Fri & Sat & Sun & Mon & Tue & Wed & Thu & Fri & Sat & Sun & Mon & Tue & Wed & Thu & Fri & Sat & Sun & Mon & Tue & Wed & Thu & Fri & Sat & Sun \\
Morning & M & M & M & M & M & \unassigned{} & \unassigned{} & M & M & M & M & M & \unassigned{} & \unassigned{} & M & M & M & M & M & \unassigned{} & \unassigned{} & M & M & M & M & M & \unassigned{} & \unassigned{} \\
Afternoon & \unassigned{} & \unassigned{} & \unassigned{} & \unassigned{} & \unassigned{} & \unassigned{} & \unassigned{} & \unassigned{} & \unassigned{} & \unassigned{} & \unassigned{} & \unassigned{} & \unassigned{} & \unassigned{} & \unassigned{} & \unassigned{} & \unassigned{} & \unassigned{} & \unassigned{} & \unassigned{} & \unassigned{} & \unassigned{} & \unassigned{} & \unassigned{} & \unassigned{} & \unassigned{} & \unassigned{} & \unassigned{} \\
Night & \unassigned{} & \unassigned{} & \unassigned{} & \unassigned{} & \unassigned{} & \unassigned{} & \unassigned{} & \unassigned{} & \unassigned{} & \unassigned{} & \unassigned{} & \unassigned{} & \unassigned{} & \unassigned{} & \unassigned{} & \unassigned{} & \unassigned{} & \unassigned{} & \unassigned{} & \unassigned{} & \unassigned{} & \unassigned{} & \unassigned{} & \unassigned{} & \unassigned{} & \unassigned{} & \unassigned{} & \unassigned{} \\
Aux-M & \unassigned{} & \unassigned{} & \unassigned{} & \unassigned{} & \unassigned{} & \unassigned{} & \unassigned{} & \unassigned{} & \unassigned{} & \unassigned{} & \unassigned{} & \unassigned{} & \unassigned{} & \unassigned{} & \unassigned{} & \unassigned{} & \unassigned{} & \unassigned{} & \unassigned{} & \unassigned{} & \unassigned{} & \unassigned{} & \unassigned{} & \unassigned{} & \unassigned{} & \unassigned{} & \unassigned{} & \unassigned{} \\
\end{tabular}


%

}%
\label{tab:nurse0}
\end{table}

\begin{table}[!htbp]
 \caption{PNO\_2's schedule}
    \centering

\resizebox{\linewidth}{!}{%
   \begin{tabular}{>{\columncolor[gray]{0.5}}l*{28}{>{\columncolor[gray]{0.8}}c}}
\rowcolor{gray}
{} & \multicolumn{7}{c}{Week 1} & \multicolumn{7}{c}{Week 2} & \multicolumn{7}{c}{Week 3} & \multicolumn{7}{c}{Week 4} \\
{} & Mon & Tue & Wed & Thu & Fri & Sat & Sun & Mon & Tue & Wed & Thu & Fri & Sat & Sun & Mon & Tue & Wed & Thu & Fri & Sat & Sun & Mon & Tue & Wed & Thu & Fri & Sat & Sun \\
Morning & M & M & M & M & M & \unassigned{} & \unassigned{} & M & M & M & M & M & \unassigned{} & \unassigned{} & M & M & M & M & M & \unassigned{} & \unassigned{} & M & M & M & M & M & \unassigned{} & \unassigned{} \\
Afternoon & \unassigned{} & \unassigned{} & \unassigned{} & \unassigned{} & \unassigned{} & \unassigned{} & \unassigned{} & \unassigned{} & \unassigned{} & \unassigned{} & \unassigned{} & \unassigned{} & \unassigned{} & \unassigned{} & \unassigned{} & \unassigned{} & \unassigned{} & \unassigned{} & \unassigned{} & \unassigned{} & \unassigned{} & \unassigned{} & \unassigned{} & \unassigned{} & \unassigned{} & \unassigned{} & \unassigned{} & \unassigned{} \\
Night & \unassigned{} & \unassigned{} & \unassigned{} & \unassigned{} & \unassigned{} & \unassigned{} & \unassigned{} & \unassigned{} & \unassigned{} & \unassigned{} & \unassigned{} & \unassigned{} & \unassigned{} & \unassigned{} & \unassigned{} & \unassigned{} & \unassigned{} & \unassigned{} & \unassigned{} & \unassigned{} & \unassigned{} & \unassigned{} & \unassigned{} & \unassigned{} & \unassigned{} & \unassigned{} & \unassigned{} & \unassigned{} \\
Aux-M & \unassigned{} & \unassigned{} & \unassigned{} & \unassigned{} & \unassigned{} & \unassigned{} & \unassigned{} & \unassigned{} & \unassigned{} & \unassigned{} & \unassigned{} & \unassigned{} & \unassigned{} & S & \unassigned{} & \unassigned{} & \unassigned{} & \unassigned{} & \unassigned{} & \unassigned{} & \unassigned{} & \unassigned{} & \unassigned{} & \unassigned{} & \unassigned{} & \unassigned{} & \unassigned{} & \unassigned{} \\
\end{tabular}

}%
\label{tab:nurse1}
\end{table}

\begin{table}[!htbp]
 \caption{SNO\_1's schedule}
    \centering
    \resizebox{\linewidth}{!}{%
   \begin{tabular}{>{\columncolor[gray]{0.5}}l*{28}{>{\columncolor[gray]{0.8}}c}}
\rowcolor{gray}
{} & \multicolumn{7}{c}{Week 1} & \multicolumn{7}{c}{Week 2} & \multicolumn{7}{c}{Week 3} & \multicolumn{7}{c}{Week 4} \\
{} & Mon & Tue & Wed & Thu & Fri & Sat & Sun & Mon & Tue & Wed & Thu & Fri & Sat & Sun & Mon & Tue & Wed & Thu & Fri & Sat & Sun & Mon & Tue & Wed & Thu & Fri & Sat & Sun \\
Morning & \unassigned{} & \unassigned{} & \unassigned{} & \unassigned{} & \unassigned{} & \unassigned{} & \unassigned{} & M & \unassigned{} & \unassigned{} & M & \unassigned{} & M & \unassigned{} & \unassigned{} & M & \unassigned{} & M & M & \unassigned{} & M & M & M & \unassigned{} & \unassigned{} & M & M & \unassigned{} \\
Afternoon & \unassigned{} & \unassigned{} & \unassigned{} & \unassigned{} & \unassigned{} & \unassigned{} & \unassigned{} & \unassigned{} & A & A & \unassigned{} & \unassigned{} & \unassigned{} & \unassigned{} & A & \unassigned{} & \unassigned{} & \unassigned{} & \unassigned{} & \unassigned{} & \unassigned{} & \unassigned{} & \unassigned{} & \unassigned{} & A & \unassigned{} & \unassigned{} & \unassigned{} \\
Night & N & N & N & N & \unassigned{} & \unassigned{} & \unassigned{} & \unassigned{} & \unassigned{} & \unassigned{} & \unassigned{} & \unassigned{} & \unassigned{} & \unassigned{} & \unassigned{} & \unassigned{} & \unassigned{} & \unassigned{} & \unassigned{} & \unassigned{} & \unassigned{} & \unassigned{} & \unassigned{} & \unassigned{} & \unassigned{} & \unassigned{} & \unassigned{} & \unassigned{} \\
Aux-M & \unassigned{} & \unassigned{} & \unassigned{} & \unassigned{} & \unassigned{} & \unassigned{} & \unassigned{} & \unassigned{} & \unassigned{} & \unassigned{} & \unassigned{} & \unassigned{} & \unassigned{} & \unassigned{} & \unassigned{} & \unassigned{} & \unassigned{} & \unassigned{} & \unassigned{} & \unassigned{} & \unassigned{} & \unassigned{} & \unassigned{} & \unassigned{} & \unassigned{} & \unassigned{} & \unassigned{} & \unassigned{} \\
\end{tabular}%
}%
\label{tab:nurse2}
\end{table}

\begin{table}[!htbp]
\caption{SNO\_2's schedule}
    \centering
    \resizebox{\linewidth}{!}{%
   \begin{tabular}{>{\columncolor[gray]{0.5}}l*{28}{>{\columncolor[gray]{0.8}}c}}
\rowcolor{gray}
{} & \multicolumn{7}{c}{Week 1} & \multicolumn{7}{c}{Week 2} & \multicolumn{7}{c}{Week 3} & \multicolumn{7}{c}{Week 4} \\
{} & Mon & Tue & Wed & Thu & Fri & Sat & Sun & Mon & Tue & Wed & Thu & Fri & Sat & Sun & Mon & Tue & Wed & Thu & Fri & Sat & Sun & Mon & Tue & Wed & Thu & Fri & Sat & Sun \\
Morning & \unassigned{} & \unassigned{} & \unassigned{} & \unassigned{} & \unassigned{} & \unassigned{} & \unassigned{} & \unassigned{} & \unassigned{} & \unassigned{} & \unassigned{} & \unassigned{} & \unassigned{} & \unassigned{} & \unassigned{} & \unassigned{} & \unassigned{} & M & M & \unassigned{} & \unassigned{} & \unassigned{} & M & \unassigned{} & \unassigned{} & \unassigned{} & \unassigned{} & M \\
Afternoon & A & A & \unassigned{} & \unassigned{} & \unassigned{} & \unassigned{} & \unassigned{} & \unassigned{} & \unassigned{} & \unassigned{} & \unassigned{} & A & A & A & A & A & A & \unassigned{} & \unassigned{} & \unassigned{} & \unassigned{} & A & \unassigned{} & \unassigned{} & A & \unassigned{} & A & \unassigned{} \\
Night & \unassigned{} & \unassigned{} & \unassigned{} & \unassigned{} & N & N & N & N & \unassigned{} & \unassigned{} & \unassigned{} & \unassigned{} & \unassigned{} & \unassigned{} & \unassigned{} & \unassigned{} & \unassigned{} & \unassigned{} & \unassigned{} & \unassigned{} & \unassigned{} & \unassigned{} & \unassigned{} & \unassigned{} & \unassigned{} & \unassigned{} & \unassigned{} & \unassigned{} \\
Aux-M & \unassigned{} & \unassigned{} & \unassigned{} & \unassigned{} & \unassigned{} & \unassigned{} & \unassigned{} & \unassigned{} & \unassigned{} & \unassigned{} & \unassigned{} & \unassigned{} & \unassigned{} & \unassigned{} & \unassigned{} & \unassigned{} & \unassigned{} & \unassigned{} & \unassigned{} & \unassigned{} & S & \unassigned{} & \unassigned{} & \unassigned{} & \unassigned{} & S & \unassigned{} & \unassigned{} \\
\end{tabular}

}%
\label{tab:nurse3}
\end{table}

\begin{table}[!htbp]
 \caption{NO\_1's schedule}
    \centering
    \resizebox{\linewidth}{!}{%
   \begin{tabular}{>{\columncolor[gray]{0.5}}l*{28}{>{\columncolor[gray]{0.8}}c}}
\rowcolor{gray}
{} & \multicolumn{7}{c}{Week 1} & \multicolumn{7}{c}{Week 2} & \multicolumn{7}{c}{Week 3} & \multicolumn{7}{c}{Week 4} \\
{} & Mon & Tue & Wed & Thu & Fri & Sat & Sun & Mon & Tue & Wed & Thu & Fri & Sat & Sun & Mon & Tue & Wed & Thu & Fri & Sat & Sun & Mon & Tue & Wed & Thu & Fri & Sat & Sun \\
Morning & \unassigned{} & M & M & \unassigned{} & M & M & M & M & \unassigned{} & \unassigned{} & \unassigned{} & \unassigned{} & \unassigned{} & \unassigned{} & \unassigned{} & M & \unassigned{} & M & M & M & \unassigned{} & \unassigned{} & \unassigned{} & M & M & \unassigned{} & \unassigned{} & M \\
Afternoon & \unassigned{} & \unassigned{} & \unassigned{} & \unassigned{} & \unassigned{} & \unassigned{} & \unassigned{} & \unassigned{} & \unassigned{} & \unassigned{} & \unassigned{} & \unassigned{} & \unassigned{} & \unassigned{} & \unassigned{} & \unassigned{} & A & \unassigned{} & \unassigned{} & \unassigned{} & \unassigned{} & A & \unassigned{} & \unassigned{} & \unassigned{} & A & \unassigned{} & \unassigned{} \\
Night & \unassigned{} & \unassigned{} & \unassigned{} & \unassigned{} & \unassigned{} & \unassigned{} & \unassigned{} & \unassigned{} & N & N & N & N & \unassigned{} & \unassigned{} & \unassigned{} & \unassigned{} & \unassigned{} & \unassigned{} & \unassigned{} & \unassigned{} & \unassigned{} & \unassigned{} & \unassigned{} & \unassigned{} & \unassigned{} & \unassigned{} & \unassigned{} & \unassigned{} \\
Aux-M & \unassigned{} & \unassigned{} & \unassigned{} & S & \unassigned{} & \unassigned{} & \unassigned{} & \unassigned{} & \unassigned{} & \unassigned{} & \unassigned{} & \unassigned{} & \unassigned{} & \unassigned{} & \unassigned{} & \unassigned{} & \unassigned{} & \unassigned{} & \unassigned{} & \unassigned{} & \unassigned{} & \unassigned{} & S & \unassigned{} & \unassigned{} & \unassigned{} & \unassigned{} & \unassigned{} \\
\end{tabular}

}%
\label{tab:nurse4}
\end{table}

\begin{table}[!htbp]
 \caption{NO\_2's schedule}
    \centering
    \resizebox{\linewidth}{!}{%
   \begin{tabular}{>{\columncolor[gray]{0.5}}l*{28}{>{\columncolor[gray]{0.8}}c}}
\rowcolor{gray}
{} & \multicolumn{7}{c}{Week 1} & \multicolumn{7}{c}{Week 2} & \multicolumn{7}{c}{Week 3} & \multicolumn{7}{c}{Week 4} \\
{} & Mon & Tue & Wed & Thu & Fri & Sat & Sun & Mon & Tue & Wed & Thu & Fri & Sat & Sun & Mon & Tue & Wed & Thu & Fri & Sat & Sun & Mon & Tue & Wed & Thu & Fri & Sat & Sun \\
Morning & \unassigned{} & M & \unassigned{} & M & \unassigned{} & \unassigned{} & \unassigned{} & \unassigned{} & \unassigned{} & \unassigned{} & M & \unassigned{} & \unassigned{} & \unassigned{} & \unassigned{} & \unassigned{} & \unassigned{} & \unassigned{} & \unassigned{} & \unassigned{} & \unassigned{} & \unassigned{} & \unassigned{} & M & M & \unassigned{} & \unassigned{} & \unassigned{} \\
Afternoon & A & \unassigned{} & \unassigned{} & \unassigned{} & \unassigned{} & A & A & A & A & \unassigned{} & \unassigned{} & \unassigned{} & \unassigned{} & \unassigned{} & \unassigned{} & \unassigned{} & \unassigned{} & \unassigned{} & \unassigned{} & A & A & A & A & \unassigned{} & \unassigned{} & \unassigned{} & \unassigned{} & A \\
Night & \unassigned{} & \unassigned{} & \unassigned{} & \unassigned{} & \unassigned{} & \unassigned{} & \unassigned{} & \unassigned{} & \unassigned{} & \unassigned{} & \unassigned{} & \unassigned{} & N & N & N & N & \unassigned{} & \unassigned{} & \unassigned{} & \unassigned{} & \unassigned{} & \unassigned{} & \unassigned{} & \unassigned{} & \unassigned{} & \unassigned{} & \unassigned{} & \unassigned{} \\
Aux-M & \unassigned{} & \unassigned{} & \unassigned{} & \unassigned{} & S & \unassigned{} & \unassigned{} & \unassigned{} & \unassigned{} & \unassigned{} & \unassigned{} & \unassigned{} & \unassigned{} & \unassigned{} & \unassigned{} & \unassigned{} & \unassigned{} & \unassigned{} & \unassigned{} & \unassigned{} & \unassigned{} & \unassigned{} & \unassigned{} & \unassigned{} & \unassigned{} & \unassigned{} & \unassigned{} & \unassigned{} \\
\end{tabular}
}%
\label{tab:nurse5}
\end{table}

\begin{table}[!htbp]
\caption{NO\_3's schedule}
    \centering
    \resizebox{\linewidth}{!}{%
   \begin{tabular}{>{\columncolor[gray]{0.5}}l*{28}{>{\columncolor[gray]{0.8}}c}}
\rowcolor{gray}
{} & \multicolumn{7}{c}{Week 1} & \multicolumn{7}{c}{Week 2} & \multicolumn{7}{c}{Week 3} & \multicolumn{7}{c}{Week 4} \\
{} & Mon & Tue & Wed & Thu & Fri & Sat & Sun & Mon & Tue & Wed & Thu & Fri & Sat & Sun & Mon & Tue & Wed & Thu & Fri & Sat & Sun & Mon & Tue & Wed & Thu & Fri & Sat & Sun \\
Morning & M & \unassigned{} & \unassigned{} & \unassigned{} & \unassigned{} & M & \unassigned{} & \unassigned{} & \unassigned{} & M & \unassigned{} & \unassigned{} & M & M & \unassigned{} & \unassigned{} & \unassigned{} & \unassigned{} & \unassigned{} & \unassigned{} & \unassigned{} & \unassigned{} & \unassigned{} & \unassigned{} & \unassigned{} & \unassigned{} & M & \unassigned{} \\
Afternoon & \unassigned{} & \unassigned{} & A & A & A & \unassigned{} & \unassigned{} & \unassigned{} & \unassigned{} & \unassigned{} & A & A & \unassigned{} & \unassigned{} & \unassigned{} & \unassigned{} & \unassigned{} & \unassigned{} & \unassigned{} & \unassigned{} & \unassigned{} & \unassigned{} & \unassigned{} & A & A & A & \unassigned{} & \unassigned{} \\
Night & \unassigned{} & \unassigned{} & \unassigned{} & \unassigned{} & \unassigned{} & \unassigned{} & \unassigned{} & \unassigned{} & \unassigned{} & \unassigned{} & \unassigned{} & \unassigned{} & \unassigned{} & \unassigned{} & \unassigned{} & \unassigned{} & N & N & N & N & \unassigned{} & \unassigned{} & \unassigned{} & \unassigned{} & \unassigned{} & \unassigned{} & \unassigned{} & \unassigned{} \\
Aux-M & \unassigned{} & \unassigned{} & \unassigned{} & \unassigned{} & \unassigned{} & \unassigned{} & S & \unassigned{} & S & \unassigned{} & \unassigned{} & \unassigned{} & \unassigned{} & \unassigned{} & \unassigned{} & \unassigned{} & \unassigned{} & \unassigned{} & \unassigned{} & \unassigned{} & \unassigned{} & \unassigned{} & \unassigned{} & \unassigned{} & \unassigned{} & \unassigned{} & \unassigned{} & \unassigned{} \\
\end{tabular}
}%
\label{tab:nurse6}
\end{table}

\begin{table}[!htbp]
    \caption{NO\_4's schedule}
    \centering
    \resizebox{\linewidth}{!}{%
   \begin{tabular}{>{\columncolor[gray]{0.5}}l*{28}{>{\columncolor[gray]{0.8}}c}}
\rowcolor{gray}
{} & \multicolumn{7}{c}{Week 1} & \multicolumn{7}{c}{Week 2} & \multicolumn{7}{c}{Week 3} & \multicolumn{7}{c}{Week 4} \\
{} & Mon & Tue & Wed & Thu & Fri & Sat & Sun & Mon & Tue & Wed & Thu & Fri & Sat & Sun & Mon & Tue & Wed & Thu & Fri & Sat & Sun & Mon & Tue & Wed & Thu & Fri & Sat & Sun \\
Morning & M & \unassigned{} & M & M & \unassigned{} & \unassigned{} & \unassigned{} & \unassigned{} & \unassigned{} & \unassigned{} & \unassigned{} & M & M & \unassigned{} & M & \unassigned{} & \unassigned{} & \unassigned{} & \unassigned{} & M & \unassigned{} & \unassigned{} & \unassigned{} & \unassigned{} & \unassigned{} & \unassigned{} & \unassigned{} & M \\
Afternoon & \unassigned{} & A & \unassigned{} & \unassigned{} & \unassigned{} & A & \unassigned{} & A & A & \unassigned{} & A & \unassigned{} & \unassigned{} & \unassigned{} & \unassigned{} & A & \unassigned{} & A & \unassigned{} & \unassigned{} & \unassigned{} & \unassigned{} & \unassigned{} & \unassigned{} & \unassigned{} & \unassigned{} & \unassigned{} & \unassigned{} \\
Night & \unassigned{} & \unassigned{} & \unassigned{} & \unassigned{} & \unassigned{} & \unassigned{} & \unassigned{} & \unassigned{} & \unassigned{} & \unassigned{} & \unassigned{} & \unassigned{} & \unassigned{} & \unassigned{} & \unassigned{} & \unassigned{} & \unassigned{} & \unassigned{} & \unassigned{} & \unassigned{} & N & N & N & N & \unassigned{} & \unassigned{} & \unassigned{} & \unassigned{} \\
Aux-M & \unassigned{} & \unassigned{} & \unassigned{} & \unassigned{} & \unassigned{} & \unassigned{} & \unassigned{} & \unassigned{} & \unassigned{} & S & \unassigned{} & \unassigned{} & \unassigned{} & \unassigned{} & \unassigned{} & \unassigned{} & \unassigned{} & \unassigned{} & S & \unassigned{} & \unassigned{} & \unassigned{} & \unassigned{} & \unassigned{} & \unassigned{} & \unassigned{} & \unassigned{} & \unassigned{} \\
\end{tabular}
}%
\label{tab:nurse7}
\end{table}

\begin{table}[!htbp]
     \caption{SSN\_1's schedule}
    \centering
    \resizebox{\linewidth}{!}{%
   \begin{tabular}{>{\columncolor[gray]{0.5}}l*{28}{>{\columncolor[gray]{0.8}}c}}
\rowcolor{gray}
{} & \multicolumn{7}{c}{Week 1} & \multicolumn{7}{c}{Week 2} & \multicolumn{7}{c}{Week 3} & \multicolumn{7}{c}{Week 4} \\
{} & Mon & Tue & Wed & Thu & Fri & Sat & Sun & Mon & Tue & Wed & Thu & Fri & Sat & Sun & Mon & Tue & Wed & Thu & Fri & Sat & Sun & Mon & Tue & Wed & Thu & Fri & Sat & Sun \\
Morning & \unassigned{} & \unassigned{} & \unassigned{} & M & M & M & M & \unassigned{} & \unassigned{} & \unassigned{} & \unassigned{} & \unassigned{} & \unassigned{} & \unassigned{} & \unassigned{} & M & M & \unassigned{} & \unassigned{} & M & M & M & M & \unassigned{} & M & M & M & \unassigned{} \\
Afternoon & A & \unassigned{} & \unassigned{} & \unassigned{} & \unassigned{} & \unassigned{} & \unassigned{} & \unassigned{} & \unassigned{} & \unassigned{} & \unassigned{} & \unassigned{} & \unassigned{} & \unassigned{} & \unassigned{} & \unassigned{} & \unassigned{} & \unassigned{} & A & \unassigned{} & \unassigned{} & \unassigned{} & \unassigned{} & \unassigned{} & \unassigned{} & \unassigned{} & \unassigned{} & \unassigned{} \\
Night & \unassigned{} & \unassigned{} & \unassigned{} & \unassigned{} & \unassigned{} & \unassigned{} & \unassigned{} & \unassigned{} & N & N & N & N & \unassigned{} & \unassigned{} & \unassigned{} & \unassigned{} & \unassigned{} & \unassigned{} & \unassigned{} & \unassigned{} & \unassigned{} & \unassigned{} & \unassigned{} & \unassigned{} & \unassigned{} & \unassigned{} & \unassigned{} & \unassigned{} \\
Aux-M & \unassigned{} & \unassigned{} & \unassigned{} & \unassigned{} & \unassigned{} & \unassigned{} & \unassigned{} & S & \unassigned{} & \unassigned{} & \unassigned{} & \unassigned{} & \unassigned{} & \unassigned{} & \unassigned{} & \unassigned{} & \unassigned{} & \unassigned{} & \unassigned{} & \unassigned{} & \unassigned{} & \unassigned{} & \unassigned{} & \unassigned{} & \unassigned{} & \unassigned{} & \unassigned{} & \unassigned{} \\
\end{tabular}
}%
\label{tab:nurse8}
\end{table}

\begin{table}[!htbp]
    \caption{SSN\_2's schedule}
    \centering
    \resizebox{\linewidth}{!}{%
   \begin{tabular}{>{\columncolor[gray]{0.5}}l*{28}{>{\columncolor[gray]{0.8}}c}}
\rowcolor{gray}
{} & \multicolumn{7}{c}{Week 1} & \multicolumn{7}{c}{Week 2} & \multicolumn{7}{c}{Week 3} & \multicolumn{7}{c}{Week 4} \\
{} & Mon & Tue & Wed & Thu & Fri & Sat & Sun & Mon & Tue & Wed & Thu & Fri & Sat & Sun & Mon & Tue & Wed & Thu & Fri & Sat & Sun & Mon & Tue & Wed & Thu & Fri & Sat & Sun \\
Morning & \unassigned{} & M & \unassigned{} & M & M & M & M & M & \unassigned{} & M & M & M & \unassigned{} & \unassigned{} & M & \unassigned{} & M & M & \unassigned{} & \unassigned{} & \unassigned{} & \unassigned{} & \unassigned{} & \unassigned{} & \unassigned{} & \unassigned{} & \unassigned{} & \unassigned{} \\
Afternoon & \unassigned{} & \unassigned{} & \unassigned{} & \unassigned{} & \unassigned{} & \unassigned{} & \unassigned{} & \unassigned{} & \unassigned{} & \unassigned{} & \unassigned{} & \unassigned{} & \unassigned{} & A & \unassigned{} & \unassigned{} & \unassigned{} & \unassigned{} & A & \unassigned{} & \unassigned{} & \unassigned{} & \unassigned{} & \unassigned{} & \unassigned{} & \unassigned{} & \unassigned{} & A \\
Night & \unassigned{} & \unassigned{} & \unassigned{} & \unassigned{} & \unassigned{} & \unassigned{} & \unassigned{} & \unassigned{} & \unassigned{} & \unassigned{} & \unassigned{} & \unassigned{} & \unassigned{} & \unassigned{} & \unassigned{} & \unassigned{} & \unassigned{} & \unassigned{} & \unassigned{} & \unassigned{} & N & N & N & N & \unassigned{} & \unassigned{} & \unassigned{} & \unassigned{} \\
Aux-M & \unassigned{} & \unassigned{} & S & \unassigned{} & \unassigned{} & \unassigned{} & \unassigned{} & \unassigned{} & \unassigned{} & \unassigned{} & \unassigned{} & \unassigned{} & \unassigned{} & \unassigned{} & \unassigned{} & \unassigned{} & \unassigned{} & \unassigned{} & \unassigned{} & \unassigned{} & \unassigned{} & \unassigned{} & \unassigned{} & \unassigned{} & \unassigned{} & \unassigned{} & \unassigned{} & \unassigned{} \\
\end{tabular}
}%
\label{tab:nurse9}
\end{table}

\begin{table}[!htbp]
    \caption{SSN\_3's schedule}
    \centering
    \resizebox{\linewidth}{!}{%
   \begin{tabular}{>{\columncolor[gray]{0.5}}l*{28}{>{\columncolor[gray]{0.8}}c}}
\rowcolor{gray}
{} & \multicolumn{7}{c}{Week 1} & \multicolumn{7}{c}{Week 2} & \multicolumn{7}{c}{Week 3} & \multicolumn{7}{c}{Week 4} \\
{} & Mon & Tue & Wed & Thu & Fri & Sat & Sun & Mon & Tue & Wed & Thu & Fri & Sat & Sun & Mon & Tue & Wed & Thu & Fri & Sat & Sun & Mon & Tue & Wed & Thu & Fri & Sat & Sun \\
Morning & \unassigned{} & \unassigned{} & \unassigned{} & \unassigned{} & \unassigned{} & \unassigned{} & M & \unassigned{} & M & \unassigned{} & \unassigned{} & \unassigned{} & \unassigned{} & M & \unassigned{} & \unassigned{} & M & \unassigned{} & \unassigned{} & \unassigned{} & M & \unassigned{} & \unassigned{} & \unassigned{} & \unassigned{} & \unassigned{} & \unassigned{} & \unassigned{} \\
Afternoon & \unassigned{} & \unassigned{} & A & A & \unassigned{} & A & \unassigned{} & A & \unassigned{} & A & \unassigned{} & \unassigned{} & A & \unassigned{} & \unassigned{} & \unassigned{} & \unassigned{} & A & A & A & \unassigned{} & \unassigned{} & \unassigned{} & A & \unassigned{} & \unassigned{} & \unassigned{} & \unassigned{} \\
Night & \unassigned{} & \unassigned{} & \unassigned{} & \unassigned{} & \unassigned{} & \unassigned{} & \unassigned{} & \unassigned{} & \unassigned{} & \unassigned{} & \unassigned{} & \unassigned{} & \unassigned{} & \unassigned{} & \unassigned{} & \unassigned{} & \unassigned{} & \unassigned{} & \unassigned{} & \unassigned{} & \unassigned{} & \unassigned{} & \unassigned{} & \unassigned{} & N & N & N & N \\
Aux-M & \unassigned{} & \unassigned{} & \unassigned{} & \unassigned{} & \unassigned{} & \unassigned{} & \unassigned{} & \unassigned{} & \unassigned{} & \unassigned{} & \unassigned{} & \unassigned{} & \unassigned{} & \unassigned{} & \unassigned{} & \unassigned{} & \unassigned{} & \unassigned{} & \unassigned{} & \unassigned{} & \unassigned{} & \unassigned{} & \unassigned{} & \unassigned{} & \unassigned{} & \unassigned{} & \unassigned{} & \unassigned{} \\
\end{tabular}

}%
\label{tab:nurse10}
\end{table}

\begin{table}[!htbp]
   \caption{SSN\_4's schedule}
    \centering
    \resizebox{\linewidth}{!}{%
   \begin{tabular}{>{\columncolor[gray]{0.5}}l*{28}{>{\columncolor[gray]{0.8}}c}}
\rowcolor{gray}
{} & \multicolumn{7}{c}{Week 1} & \multicolumn{7}{c}{Week 2} & \multicolumn{7}{c}{Week 3} & \multicolumn{7}{c}{Week 4} \\
{} & Mon & Tue & Wed & Thu & Fri & Sat & Sun & Mon & Tue & Wed & Thu & Fri & Sat & Sun & Mon & Tue & Wed & Thu & Fri & Sat & Sun & Mon & Tue & Wed & Thu & Fri & Sat & Sun \\
Morning & \unassigned{} & \unassigned{} & M & \unassigned{} & \unassigned{} & \unassigned{} & \unassigned{} & \unassigned{} & \unassigned{} & \unassigned{} & \unassigned{} & \unassigned{} & M & M & \unassigned{} & \unassigned{} & M & M & M & M & \unassigned{} & \unassigned{} & \unassigned{} & M & \unassigned{} & \unassigned{} & M & \unassigned{} \\
Afternoon & \unassigned{} & A & \unassigned{} & \unassigned{} & \unassigned{} & \unassigned{} & \unassigned{} & \unassigned{} & \unassigned{} & \unassigned{} & \unassigned{} & A & \unassigned{} & \unassigned{} & \unassigned{} & \unassigned{} & \unassigned{} & \unassigned{} & \unassigned{} & \unassigned{} & A & \unassigned{} & \unassigned{} & \unassigned{} & A & A & \unassigned{} & A \\
Night & \unassigned{} & \unassigned{} & \unassigned{} & \unassigned{} & N & N & N & N & \unassigned{} & \unassigned{} & \unassigned{} & \unassigned{} & \unassigned{} & \unassigned{} & \unassigned{} & \unassigned{} & \unassigned{} & \unassigned{} & \unassigned{} & \unassigned{} & \unassigned{} & \unassigned{} & \unassigned{} & \unassigned{} & \unassigned{} & \unassigned{} & \unassigned{} & \unassigned{} \\
Aux-M & \unassigned{} & \unassigned{} & \unassigned{} & \unassigned{} & \unassigned{} & \unassigned{} & \unassigned{} & \unassigned{} & \unassigned{} & \unassigned{} & \unassigned{} & \unassigned{} & \unassigned{} & \unassigned{} & \unassigned{} & S & \unassigned{} & \unassigned{} & \unassigned{} & \unassigned{} & \unassigned{} & \unassigned{} & \unassigned{} & \unassigned{} & \unassigned{} & \unassigned{} & \unassigned{} & \unassigned{} \\
\end{tabular}

}%
\label{tab:nurse11}
\end{table}

\begin{table}[!htbp]
\caption{SSN\_5's schedule}
    \centering
    \resizebox{\linewidth}{!}{%
   \begin{tabular}{>{\columncolor[gray]{0.5}}l*{28}{>{\columncolor[gray]{0.8}}c}}
\rowcolor{gray}
{} & \multicolumn{7}{c}{Week 1} & \multicolumn{7}{c}{Week 2} & \multicolumn{7}{c}{Week 3} & \multicolumn{7}{c}{Week 4} \\
{} & Mon & Tue & Wed & Thu & Fri & Sat & Sun & Mon & Tue & Wed & Thu & Fri & Sat & Sun & Mon & Tue & Wed & Thu & Fri & Sat & Sun & Mon & Tue & Wed & Thu & Fri & Sat & Sun \\
Morning & \unassigned{} & M & \unassigned{} & M & M & M & M & \unassigned{} & M & M & \unassigned{} & M & M & M & \unassigned{} & M & M & \unassigned{} & M & M & M & M & M & \unassigned{} & \unassigned{} & M & M & M \\
Afternoon & \unassigned{} & \unassigned{} & \unassigned{} & \unassigned{} & \unassigned{} & \unassigned{} & \unassigned{} & \unassigned{} & \unassigned{} & \unassigned{} & \unassigned{} & \unassigned{} & \unassigned{} & \unassigned{} & \unassigned{} & \unassigned{} & \unassigned{} & \unassigned{} & \unassigned{} & \unassigned{} & \unassigned{} & \unassigned{} & \unassigned{} & \unassigned{} & \unassigned{} & \unassigned{} & \unassigned{} & \unassigned{} \\
Night & \unassigned{} & \unassigned{} & \unassigned{} & \unassigned{} & \unassigned{} & \unassigned{} & \unassigned{} & \unassigned{} & \unassigned{} & \unassigned{} & \unassigned{} & \unassigned{} & \unassigned{} & \unassigned{} & \unassigned{} & \unassigned{} & \unassigned{} & \unassigned{} & \unassigned{} & \unassigned{} & \unassigned{} & \unassigned{} & \unassigned{} & \unassigned{} & \unassigned{} & \unassigned{} & \unassigned{} & \unassigned{} \\
Aux-M & S & \unassigned{} & \unassigned{} & \unassigned{} & \unassigned{} & \unassigned{} & \unassigned{} & \unassigned{} & \unassigned{} & \unassigned{} & S & \unassigned{} & \unassigned{} & \unassigned{} & S & \unassigned{} & \unassigned{} & \unassigned{} & \unassigned{} & \unassigned{} & \unassigned{} & \unassigned{} & \unassigned{} & S & \unassigned{} & \unassigned{} & \unassigned{} & \unassigned{} \\
\end{tabular}

}%
\label{tab:nurse12}
\end{table}

\begin{table}[!htbp]
    \caption{SSN\_6's schedule}
    \centering
    \resizebox{\linewidth}{!}{%
   \begin{tabular}{>{\columncolor[gray]{0.5}}l*{28}{>{\columncolor[gray]{0.8}}c}}
\rowcolor{gray}
{} & \multicolumn{7}{c}{Week 1} & \multicolumn{7}{c}{Week 2} & \multicolumn{7}{c}{Week 3} & \multicolumn{7}{c}{Week 4} \\
{} & Mon & Tue & Wed & Thu & Fri & Sat & Sun & Mon & Tue & Wed & Thu & Fri & Sat & Sun & Mon & Tue & Wed & Thu & Fri & Sat & Sun & Mon & Tue & Wed & Thu & Fri & Sat & Sun \\
Morning & \unassigned{} & \unassigned{} & M & \unassigned{} & \unassigned{} & M & \unassigned{} & M & \unassigned{} & M & \unassigned{} & \unassigned{} & \unassigned{} & \unassigned{} & \unassigned{} & \unassigned{} & \unassigned{} & \unassigned{} & \unassigned{} & \unassigned{} & \unassigned{} & \unassigned{} & \unassigned{} & \unassigned{} & M & \unassigned{} & \unassigned{} & M \\
Afternoon & \unassigned{} & A & \unassigned{} & \unassigned{} & A & \unassigned{} & A & \unassigned{} & A & \unassigned{} & \unassigned{} & \unassigned{} & \unassigned{} & \unassigned{} & \unassigned{} & \unassigned{} & \unassigned{} & \unassigned{} & \unassigned{} & A & A & \unassigned{} & A & A & \unassigned{} & \unassigned{} & A & \unassigned{} \\
Night & \unassigned{} & \unassigned{} & \unassigned{} & \unassigned{} & \unassigned{} & \unassigned{} & \unassigned{} & \unassigned{} & \unassigned{} & \unassigned{} & \unassigned{} & \unassigned{} & N & N & N & N & \unassigned{} & \unassigned{} & \unassigned{} & \unassigned{} & \unassigned{} & \unassigned{} & \unassigned{} & \unassigned{} & \unassigned{} & \unassigned{} & \unassigned{} & \unassigned{} \\
Aux-M & \unassigned{} & \unassigned{} & \unassigned{} & \unassigned{} & \unassigned{} & \unassigned{} & \unassigned{} & \unassigned{} & \unassigned{} & \unassigned{} & \unassigned{} & \unassigned{} & \unassigned{} & \unassigned{} & \unassigned{} & \unassigned{} & \unassigned{} & \unassigned{} & \unassigned{} & \unassigned{} & \unassigned{} & \unassigned{} & \unassigned{} & \unassigned{} & \unassigned{} & \unassigned{} & \unassigned{} & \unassigned{} \\
\end{tabular}
}%
\label{tab:nurse13}
\end{table}

\begin{table}[!htbp]
\caption{SSN\_7's schedule}
    \centering
    \resizebox{\linewidth}{!}{%
   \begin{tabular}{>{\columncolor[gray]{0.5}}l*{28}{>{\columncolor[gray]{0.8}}c}}
\rowcolor{gray}
{} & \multicolumn{7}{c}{Week 1} & \multicolumn{7}{c}{Week 2} & \multicolumn{7}{c}{Week 3} & \multicolumn{7}{c}{Week 4} \\
{} & Mon & Tue & Wed & Thu & Fri & Sat & Sun & Mon & Tue & Wed & Thu & Fri & Sat & Sun & Mon & Tue & Wed & Thu & Fri & Sat & Sun & Mon & Tue & Wed & Thu & Fri & Sat & Sun \\
Morning & \unassigned{} & \unassigned{} & \unassigned{} & \unassigned{} & M & M & \unassigned{} & \unassigned{} & \unassigned{} & \unassigned{} & \unassigned{} & M & M & \unassigned{} & \unassigned{} & \unassigned{} & \unassigned{} & \unassigned{} & \unassigned{} & \unassigned{} & \unassigned{} & \unassigned{} & \unassigned{} & \unassigned{} & \unassigned{} & \unassigned{} & M & \unassigned{} \\
Afternoon & \unassigned{} & \unassigned{} & A & A & \unassigned{} & \unassigned{} & A & \unassigned{} & \unassigned{} & A & A & \unassigned{} & \unassigned{} & A & A & \unassigned{} & \unassigned{} & \unassigned{} & \unassigned{} & \unassigned{} & \unassigned{} & \unassigned{} & \unassigned{} & A & A & A & \unassigned{} & \unassigned{} \\
Night & \unassigned{} & \unassigned{} & \unassigned{} & \unassigned{} & \unassigned{} & \unassigned{} & \unassigned{} & \unassigned{} & \unassigned{} & \unassigned{} & \unassigned{} & \unassigned{} & \unassigned{} & \unassigned{} & \unassigned{} & \unassigned{} & N & N & N & N & \unassigned{} & \unassigned{} & \unassigned{} & \unassigned{} & \unassigned{} & \unassigned{} & \unassigned{} & \unassigned{} \\
Aux-M & \unassigned{} & S & \unassigned{} & \unassigned{} & \unassigned{} & \unassigned{} & \unassigned{} & \unassigned{} & \unassigned{} & \unassigned{} & \unassigned{} & \unassigned{} & \unassigned{} & \unassigned{} & \unassigned{} & \unassigned{} & \unassigned{} & \unassigned{} & \unassigned{} & \unassigned{} & \unassigned{} & \unassigned{} & \unassigned{} & \unassigned{} & \unassigned{} & \unassigned{} & \unassigned{} & S \\
\end{tabular}

}%
\label{tab:nurse14}
\end{table}

\begin{table}[!htbp]
\caption{SSN\_8's schedule}
    \centering
    \resizebox{\linewidth}{!}{%
   \begin{tabular}{>{\columncolor[gray]{0.5}}l*{28}{>{\columncolor[gray]{0.8}}c}}
\rowcolor{gray}
{} & \multicolumn{7}{c}{Week 1} & \multicolumn{7}{c}{Week 2} & \multicolumn{7}{c}{Week 3} & \multicolumn{7}{c}{Week 4} \\
{} & Mon & Tue & Wed & Thu & Fri & Sat & Sun & Mon & Tue & Wed & Thu & Fri & Sat & Sun & Mon & Tue & Wed & Thu & Fri & Sat & Sun & Mon & Tue & Wed & Thu & Fri & Sat & Sun \\
Morning & M & M & \unassigned{} & \unassigned{} & \unassigned{} & \unassigned{} & M & \unassigned{} & M & \unassigned{} & M & \unassigned{} & \unassigned{} & M & \unassigned{} & \unassigned{} & \unassigned{} & \unassigned{} & \unassigned{} & M & \unassigned{} & \unassigned{} & \unassigned{} & \unassigned{} & \unassigned{} & \unassigned{} & \unassigned{} & \unassigned{} \\
Afternoon & \unassigned{} & \unassigned{} & \unassigned{} & \unassigned{} & A & A & \unassigned{} & \unassigned{} & \unassigned{} & \unassigned{} & \unassigned{} & A & A & \unassigned{} & A & A & \unassigned{} & A & \unassigned{} & \unassigned{} & \unassigned{} & \unassigned{} & \unassigned{} & \unassigned{} & \unassigned{} & \unassigned{} & \unassigned{} & A \\
Night & \unassigned{} & \unassigned{} & \unassigned{} & \unassigned{} & \unassigned{} & \unassigned{} & \unassigned{} & \unassigned{} & \unassigned{} & \unassigned{} & \unassigned{} & \unassigned{} & \unassigned{} & \unassigned{} & \unassigned{} & \unassigned{} & \unassigned{} & \unassigned{} & \unassigned{} & \unassigned{} & N & N & N & N & \unassigned{} & \unassigned{} & \unassigned{} & \unassigned{} \\
Aux-M & \unassigned{} & \unassigned{} & \unassigned{} & \unassigned{} & \unassigned{} & \unassigned{} & \unassigned{} & \unassigned{} & \unassigned{} & \unassigned{} & \unassigned{} & \unassigned{} & \unassigned{} & \unassigned{} & \unassigned{} & \unassigned{} & \unassigned{} & \unassigned{} & \unassigned{} & \unassigned{} & \unassigned{} & \unassigned{} & \unassigned{} & \unassigned{} & \unassigned{} & \unassigned{} & \unassigned{} & \unassigned{} \\
\end{tabular}

}%
\label{tab:nurse15}
\end{table}

\begin{table}[!htbp]
    \caption{SSN\_9's schedule}
    \centering
   \resizebox{\linewidth}{!}{%
   \begin{tabular}{>{\columncolor[gray]{0.5}}l*{28}{>{\columncolor[gray]{0.8}}c}}
\rowcolor{gray}
{} & \multicolumn{7}{c}{Week 1} & \multicolumn{7}{c}{Week 2} & \multicolumn{7}{c}{Week 3} & \multicolumn{7}{c}{Week 4} \\
{} & Mon & Tue & Wed & Thu & Fri & Sat & Sun & Mon & Tue & Wed & Thu & Fri & Sat & Sun & Mon & Tue & Wed & Thu & Fri & Sat & Sun & Mon & Tue & Wed & Thu & Fri & Sat & Sun \\
Morning & \unassigned{} & \unassigned{} & M & \unassigned{} & \unassigned{} & M & M & \unassigned{} & \unassigned{} & \unassigned{} & M & M & M & \unassigned{} & M & M & \unassigned{} & \unassigned{} & \unassigned{} & M & M & \unassigned{} & \unassigned{} & M & \unassigned{} & \unassigned{} & \unassigned{} & \unassigned{} \\
Afternoon & A & \unassigned{} & \unassigned{} & \unassigned{} & \unassigned{} & \unassigned{} & \unassigned{} & \unassigned{} & \unassigned{} & A & \unassigned{} & \unassigned{} & \unassigned{} & A & \unassigned{} & \unassigned{} & A & \unassigned{} & \unassigned{} & \unassigned{} & \unassigned{} & \unassigned{} & \unassigned{} & \unassigned{} & \unassigned{} & \unassigned{} & \unassigned{} & \unassigned{} \\
Night & \unassigned{} & \unassigned{} & \unassigned{} & \unassigned{} & \unassigned{} & \unassigned{} & \unassigned{} & \unassigned{} & \unassigned{} & \unassigned{} & \unassigned{} & \unassigned{} & \unassigned{} & \unassigned{} & \unassigned{} & \unassigned{} & \unassigned{} & \unassigned{} & \unassigned{} & \unassigned{} & \unassigned{} & \unassigned{} & \unassigned{} & \unassigned{} & N & N & N & N \\
Aux-M & \unassigned{} & \unassigned{} & \unassigned{} & \unassigned{} & \unassigned{} & \unassigned{} & \unassigned{} & \unassigned{} & \unassigned{} & \unassigned{} & \unassigned{} & \unassigned{} & \unassigned{} & \unassigned{} & \unassigned{} & \unassigned{} & \unassigned{} & \unassigned{} & \unassigned{} & \unassigned{} & \unassigned{} & \unassigned{} & \unassigned{} & \unassigned{} & \unassigned{} & \unassigned{} & \unassigned{} & \unassigned{} \\
\end{tabular}

}%
\label{tab:nurse16}
\end{table}

\begin{table}[!htbp]
    \caption{SSN\_10's schedule}
    \centering
    \resizebox{\linewidth}{!}{%
   %
}%
\label{tab:nurse18}
\end{table}

\begin{table}[!htbp]
      \caption{SN\_1's schedule}
    \centering
    \resizebox{\linewidth}{!}{%
   %

}%
\label{tab:nurse19}
\end{table}

\begin{table}[!htbp]
    \caption{SN\_2's schedule}
    \centering
    \resizebox{\linewidth}{!}{%
   %
}%
\label{tab:nurse20}
\end{table}

\begin{table}[!htbp]
    \caption{PNA's schedule}
    \centering
    \resizebox{\linewidth}{!}{%
   %
}%
\label{tab:nurse21}
\end{table}

\begin{table}[!htbp]
    \caption{SNA's schedule}
    \centering
    \resizebox{\linewidth}{!}{%
   %
}%
\label{tab:nurse22}
\end{table}
\begin{table}[!htbp]
    \caption{NA's schedule}
    \centering
    \resizebox{\linewidth}{!}{%
   %
}%
\label{tab:nurse23}
\end{table}

\begin{table}[!htbp]
    \caption{PHCA's schedule}
    \centering
    \resizebox{\linewidth}{!}{%
   %

}%
\label{tab:nurse24}
\end{table}

\end{document}